\documentclass[12pt]{article}
\usepackage[margin=1in]{geometry}
\usepackage[utf8]{inputenc}
\usepackage[T1]{fontenc}
\usepackage{lmodern}
\usepackage[english]{babel}
\usepackage{amsmath,amsthm,amssymb,amsfonts}
\usepackage{enumitem}
\usepackage{xcolor}
\usepackage[hidelinks]{hyperref}
\hypersetup{
  pdftitle={Large-data global bounded solutions in a three-dimensional doubly degenerate nutrient-taxis system},
  pdfauthor={Minh Le}
}

\newtheorem{definition}{Definition}[section]

\providecommand{\keywords}[1]
{
  \small
  \textbf{\textit{Keywords:}} #1
}

\newcommand{\MSC}[1]{%
  \small
  \textbf{\textit{Mathematics Subject Classification:}} #1
}
\title{Large-data global bounded solutions in a three-dimensional doubly degenerate nutrient-taxis system }
\author{Minh Le\thanks{
Institute for Theoretical Sciences, Westlake Institute for Advanced Study, Westlake University, 600 Dunyu Road, Xihu District, Hangzhou 310030, Zhejiang Province, P.R. China (\texttt{leminh@westlake.edu.cn})}}
\date{}

\begin{document}
\maketitle

\begin{abstract}
This paper investigates the following doubly degenerate nutrient-taxis system
\begin{equation*}
\begin{cases}
    u_t = \nabla\cdot(uv\nabla u)
    - \chi\nabla\cdot(u^2v\nabla v) + \ell uv,\\
    v_t = \Delta v - uv,
\end{cases}
\end{equation*}
in a smoothly bounded convex domain
$\Omega\subset\mathbb{R}^3$, where $\chi>0$ and $\ell \geq 0$. We prove that, under homogeneous Neumann boundary conditions and for suitably regular initial data, the system admits a global weak solution that remains uniformly bounded in time. Our proof relies on the construction of an appropriate entropy functional, several interpolation inequalities, a bootstrapping argument, and a Moser-type iteration.
\end{abstract}

\keywords{Degenerate diffusion; Chemotaxis; Global existence}\\
\MSC{35B35, 35K45, 35K55, 92C15, 92C17}

\numberwithin{equation}{section}
\newtheorem{theorem}{Theorem}[section]
\newtheorem{lemma}[theorem]{Lemma}
\newtheorem{remark}{Remark}[section]
\newtheorem{Prop}[theorem]{Proposition}
\newtheorem{Def}{Definition}[section]
\newtheorem{Corollary}{Corollary}[theorem]
\allowdisplaybreaks

\section{Introduction}

In this paper, we are concerned with solutions to the following nonlinear parabolic system
\begin{equation}\label{1}
\begin{cases}
    u_t = \nabla\cdot(uv\nabla u)
          -\chi\nabla\cdot(u^2v\nabla v)+\ell uv,
        & x\in\Omega,\ t>0,\\[2mm]
    v_t = \Delta v-uv,
        & x\in\Omega,\ t>0,\\[2mm]
    (uv\nabla u-\chi u^2v\nabla v)\cdot\nu
        =\nabla v\cdot\nu=0,
        & x\in\partial\Omega,\ t>0,\\[2mm]
    u(x,0)=u_0(x),\quad v(x,0)=v_0(x),
        & x\in\Omega,
\end{cases}
\end{equation}
in a smoothly, bounded, convex domain $\Omega \subset \mathbb{R}^3$,
where $\chi>0$ and $\ell \geq 0$. Here, $\nu$ denotes the outward
unit normal to $\partial\Omega$, and $u_0$ and $v_0$ prescribe the
initial data. In the case $\chi=0$, Kawasaki et al.~\cite{KAMTN}
used this system to describe the motion of \emph{Bacillus subtilis}
on nutrient-poor agar. Here, $u=u(x,t)$ is the bacterial density,
and $v=v(x,t)$ is the nutrient concentration at position
$x$ and time $t$. The nutrient diffuses through
the medium and is consumed by the bacteria at a rate of $uv$.
The term $\ell uv$ describes the resulting bacterial growth,
with $\ell\geq 0$ denoting the growth yield per unit of nutrient
consumed. The double degeneracy of \eqref{1} arises from the bacterial
diffusion coefficient $uv$, which vanishes wherever either
the bacterial density or the nutrient concentration is zero.
The numerical simulation in \cite{KAMTN} matches the experimental
results reported in \cite{FM1991,OMM1992}, which show that colonies
of this bacterium can develop intricate branching patterns reminiscent
of snowflakes. In 2013, Leyva, M\'alaga, and Plaza~\cite{JCR2013}
extended this model to incorporate the nutrient taxis term
$\chi \nabla \cdot (u^2v \nabla v)$ with $\chi>0$. This term describes
the tendency of bacteria to migrate toward regions of higher nutrient
concentration. Their simulations suggested that nutrient taxis can
accelerate the advance of the colony front and alter the branching
pattern.

Let us recall some mathematical results concerning the global
existence, boundedness, and large-time behavior of solutions to
\eqref{1}. In 2021, Winkler \cite{WinklerAMS} established the global
existence of weak solutions to \eqref{1} in one space dimension.
He further showed that these solutions converge to a nontrivial
steady state. At that time, however, the question of global
solvability in two space dimensions remained open.

An important step toward resolving this question was taken by
Li \cite{Li2022}, who introduced the following more general system
\begin{equation}\label{1'}
\begin{cases}
    u_t = \nabla\cdot(uv\nabla u)
          -\chi\nabla\cdot(u^\alpha v\nabla v)+\ell uv,
        & x\in\Omega,\ t>0,\\[2mm]
    v_t = \Delta v-uv,
        & x\in\Omega,\ t>0,
\end{cases}
\end{equation}
where $\chi>0$, $\alpha\geq 1$, and $\ell\geq 0$. In two space dimensions, Li \cite{Li2022} established the global
existence of weak solutions for $\alpha\in(1,\frac32)$.
Subsequently, Winkler \cite{Winkler-2024} extended the admissible
range of $\alpha$ to $[1,2)$ and additionally established the
uniform-in-time boundedness of the resulting solutions in
$L^\infty(\Omega)$.

The critical case $\alpha=2$, however, remained open until 2026,
when Zhang and Li \cite{ZY2026} provided an affirmative answer
to the question of global solvability of \eqref{1} in bounded two-dimensional domains. More precisely, they established the existence of
global weak solutions that remain uniformly bounded in time.
They further showed that these solutions converge to nonconstant
steady states provided that $u_0$ is nonconstant and $v_0$ is
sufficiently small.

In the physically relevant case $n=3$, establishing the global existence and boundedness of solutions
to \eqref{1} presents considerably greater challenges than in
lower dimensions, as standard interpolation inequalities alone
appear insufficient to derive the required a priori estimates.
Nevertheless, significant progress has been made in the study
of the relaxed system \eqref{1'}.
For $\alpha\in(\frac76,\frac{13}{9})$, Li \cite{Li2022}
established the existence of global weak solutions that remain
uniformly bounded in $L^p(\Omega)$ for every $p\in(1,\infty)$.
More recently, De-Ji, Huang, and Wang \cite{DAY2026} obtained
a global existence result for larger values of $\alpha$.
Specifically, they proved that for
$\alpha\in(\frac32,\frac{19}{12})$, the system \eqref{1'} admits
global weak solutions and established their convergence to
nonconstant steady states under suitable assumptions on the
initial data. Moreover, De-Ji and Wang \cite{DW2026} showed that
these global weak solutions are uniformly bounded in
$L^\infty(\Omega)$.

Further progress was made by Le \cite{Le2026JDE}, who extended
the range of admissible exponents and obtained results in higher
dimensions. More precisely, it was shown that if
\[
    \alpha\in\left[1,\frac52-\frac n4\right)
    \qquad\text{with}\qquad n\in\{3,4,5\},
\]
then the system \eqref{1'} admits a global bounded weak solution
that converges to a nontrivial steady state.
In particular, this result covers the entire range
$\alpha\in[1,\frac74)$ in three space dimensions.
Moreover, Tran and Yang \cite{Ngoc2026} established the global
existence of weak solutions to \eqref{1'} for
$\alpha\in[0,2)$ in three space dimensions.
For further results concerning the global solvability,
boundedness, and large-time behavior of solutions to various
generalizations of \eqref{1}, we refer the reader to
\cite{TSD2026,Pan2024,Pan2026,Tao+Winkler2026,Wu2024,Wu2026,Zhang+Li2026}.

In light of the aforementioned results, the following question
arises naturally.
\begin{quote}
    \textit{Does the system \eqref{1} admit a global bounded weak
    solution in three space dimensions?}
\end{quote}

A partial answer to this question was recently provided by
Winkler and Wu \cite{Winkler+Wu2026}, who established the global
existence of uniformly bounded weak solutions to \eqref{1}
under a suitable smallness assumption on the initial data.
Whether the same conclusion holds for arbitrarily large initial
data has remained open.

The main objective of the present paper is to answer the above
question. More precisely, we establish the
existence of a global weak solution to \eqref{1} that remains
uniformly bounded in time and converges to a nontrivial steady
state as $t\to\infty$, without imposing any smallness assumption
on the initial data. The following theorem states our result on the global existence and boundedness of weak solutions to \eqref{1}.
\begin{theorem}\label{thm1}
    Let $\Omega \subset \mathbb{R}^3$ be a bounded convex domain with
    smooth boundary, and let $\chi>0$ and $\ell\geq 0$.
    Then, for any initial data $(u_0,v_0)$ satisfying
    \begin{equation} \label{ini}
    \begin{cases}
        u_0 \in W^{1, \infty}(\Omega) \, \text{with } u_0 \geq 0 \, \, \text{and } \int_\Omega \ln u_0 >- \infty, \qquad \text{and} \\
        v_0\in W^{1, \infty}(\Omega) \, \text{with } v_0>0  \, \,\text{in } \Bar{\Omega},
    \end{cases}
\end{equation}
    the system \eqref{1} possesses a global weak solution $(u,v)$
    in the sense of Definition~\ref{Def} with the regularity
    \begin{equation}\label{thm1-1}
        \begin{aligned}
            u &\in C^0\left(\overline{\Omega}\times[0,\infty)\right),\\
            v &\in C^0\left(\overline{\Omega}\times[0,\infty)\right)
            \cap C^{2,1}\left(\overline{\Omega}\times(0,\infty)\right).
        \end{aligned}
    \end{equation}
    Moreover, $u\geq 0$ and $v>0$ throughout
    $\overline{\Omega}\times(0,\infty)$, and the solution is uniformly bounded in the sense that
    \begin{equation}\label{thm1-2}
        \sup_{t>0}
        \left\{
            \|u(\cdot,t)\|_{L^\infty(\Omega)}
            +\|v(\cdot,t)\|_{W^{1,\infty}(\Omega)}
        \right\}<\infty.
    \end{equation}
\end{theorem}
\begin{remark}
    Theorem~\ref{thm1} establishes the existence of a
    uniformly bounded global weak solution to \eqref{1}
    in the physically relevant dimension $n=3$, thereby
    improving upon the results of \cite{Winkler+Wu2026}
    by removing the smallness assumption on the initial
    data. It also complements the global existence and
    boundedness results obtained in dimensions one and
    two in \cite{WinklerAMS} and \cite{ZY2026},
    respectively. Moreover, with suitable modifications,
    the approach developed in the present paper also
    allows us to recover both of these lower-dimensional
    results.
\end{remark}

The following proposition, analogous to the results
established in \cite{TSD2026,Le2026JDE,WinklerAMS},
characterizes the large-time behavior of the global weak
solution obtained in Theorem~\ref{thm1}.

\begin{Prop}
\label{thm2}
    Let $\Omega \subset \mathbb{R}^3$ be a bounded convex domain with smooth boundary, and let $\chi>0$ and $\ell\geq 0$. Assume that \eqref{ini} holds. Then the global weak solution $(u,v)$ of \eqref{1} has the following long-time behavior. There exists $u_\infty \in C^0(\overline{\Omega})$ such that
    \begin{align} \label{thm2-1}
            u(\cdot,t) \to u_\infty \quad \text{and} \quad v(\cdot,t) \to 0 \quad \text{in } L^\infty(\Omega) \text{ as } t\to\infty.
    \end{align}
     The limit function satisfies $u_\infty = w(\cdot,1)$, where $w\in C^0 \left ( \Bar{\Omega}\times [0,1] \right )$ is a weak solution of
    \begin{equation*}
        \begin{cases}
            w_\tau = \nabla \cdot (a(x, \tau ) w \nabla w)- \nabla \cdot (b(x,\tau ) w^2)+\ell a(x,\tau ) w, \quad &x\in \Omega, \tau \in (0,1), \\
            \nabla w \cdot \nu =0,\quad &x\in \partial \Omega, \tau \in (0,1), \\
            w(x,0)= {u_0(x)}, \quad&x\in \Omega
        \end{cases}
    \end{equation*}
    in the sense that $w^2 \in L^1_{loc}\left ( [0,1); W^{1,1}(\Omega)\right )$ and
    \begin{align} \label{thm2-2}
        - \int_0^1 \int_\Omega w \varphi_\tau - \int_\Omega {u_0}\varphi(\cdot,0)&= -\frac{1}{2}\int_0^1\int_\Omega a(x, \tau) \nabla w^2 \cdot \nabla \varphi+ \int_0^1\int_\Omega b(x,\tau ) w^2 \cdot \nabla \varphi\notag \\&\quad+ \ell \int_0^1\int_\Omega a(x,\tau )w \varphi
    \end{align}
    for all $\varphi \in C^1_0\left ( \Bar{\Omega}\times [0, 1) \right )$.
   For $(x,\tau )\in \Omega \times (0,1)$, we define
    {    \begin{align*}
        a(x,\tau ):= L \cdot \frac{v(x, \phi^{-1}(\tau ))}{\left \| v(\cdot, \phi^{-1}(\tau )) \right \|_{L^\infty(\Omega)} } \quad \text{and }\quad b(x,\tau ):= \chi L \cdot \frac{v(x, \phi^{-1}(\tau )) \nabla v(x, \phi^{-1}(\tau ))}{\left \| v(\cdot, \phi^{-1}(\tau ) ) \right \|_{L^\infty(\Omega)}} ,
    \end{align*}}
    where
    \begin{align*}
    L:= \int_0^\infty \left \| v(\cdot,s) \right \|_{L^\infty(\Omega)}\, ds
    \end{align*}
    and
    \begin{align*}
        \phi(t):= \frac{1}{L} \cdot \int_0^t \left \| v(\cdot,s) \right \|_{L^\infty(\Omega)}\, ds , \quad t \geq 0 \, \text{and } \tau = \phi(t).
    \end{align*}
    Moreover, there exists $C>0$ such that
    \begin{align} \label{thm2-3}
        \frac{1}{C} \leq a(x,\tau) \leq C \quad \text{and } \quad |b(x,\tau)| \leq C \quad \text{for all }(x,\tau )\in \Omega \times (0,1).
    \end{align}
\end{Prop}

In line with the results of
\cite{WinklerAMS,WinklerCVPDE,Winkler2024,ZY2026},
we further show that the limiting profile $u_\infty$ obtained
in Proposition~\ref{thm2} is spatially inhomogeneous whenever
$u_0$ is nonconstant and the initial nutrient mass
$\int_\Omega v_0$ is sufficiently small.

\begin{Prop} \label{Prop2}
    Let $\Omega \subset \mathbb{R}^3$ be a bounded convex domain with smooth boundary, and let $\chi>0$ and $\ell\geq 0$. Assume that $(u_0, v_0)$ satisfies \eqref{ini} and suppose that \(u_0 \not\equiv const \). There exists $\delta>0$ such that if
    \begin{align*}
        \int_\Omega v_0 \leq \delta,
    \end{align*}
    then the corresponding limit function $u_\infty$ obtained in Proposition~\ref{thm2} satisfies
    \begin{align*}
        u_\infty \not\equiv const.
    \end{align*}
\end{Prop}
\paragraph{Main ideas.}
The main difficulty in proving Theorem~\ref{thm1} is to control
the quadratic taxis flux for arbitrarily large initial data.
A common approach to doubly degenerate nutrient-taxis systems
(see, e.g., \cite{DAY2026,Le2026JDE,Li2022,Winkler-2024,ZY2026})
is to combine the entropy $\int_\Omega u\ln u$ with the weighted
gradient integral $H(t):=\int_\Omega |\nabla v|^4/v^3$.
For \eqref{1}, estimating the taxis term against the available
dissipation leads to the cubic integral $\int_\Omega u^3v$.
This approach has proved effective in one and two dimensions.
In three dimensions, however, the interpolation inequality
\eqref{LM-1} with $p=1$ yields only the exponent $7/3$,
which is insufficient to control the cubic term.

Our key observation is that a suitable modification of the
entropy reduces the power of $u$ that we need to control from
three to two. Adapting an idea from the analysis of the
Keller--Segel system in \cite{NSY}, we introduce the functional
\[
    F(t):=\int_\Omega u\ln u-\chi\int_\Omega uv+aH(t),
\]
where $a>0$ is sufficiently small. The correction term
$-\chi\int_\Omega uv$ allows us to treat diffusion and taxis
together. Their combined contribution to the entropy
dissipation is $\int_\Omega v|\nabla u-\chi u\nabla v|^2$.
The principal term that remains to be controlled is the
quadratic integral $\int_\Omega u^2v$ (Lemma~\ref{LGPT}). By \eqref{W-2}, this same dissipation controls the growth of
$H$, whose evolution supplies a second dissipative term,
$\int_\Omega u|\nabla v|^4/v^3$. Together, these two terms
control $\int_\Omega u^{2}v$ up to a remainder that is
integrable in time (Lemma~\ref{LMGPT}).

To establish higher integrability of $u$, we adapt the
bootstrap argument of \cite{Le2026JDE,Ngoc2026}. At each
step, we derive a uniform $L^p(\Omega)$ bound for $u$
together with a space-time $L^1$ bound for
$u^{p-1}v|\nabla u|^2$. The starting case $p=1$ requires
some care. The mass bound gives the first estimate, but the
entropy dissipation controls only the combination
$\nabla u-\chi u\nabla v$. In Lemma~\ref{Lp0}, we recover
the required bound for $v|\nabla u|^2$ by first estimating
$u^2v|\nabla v|^2$ in space and time. Using the uniform bound for $H$ and the interpolation
inequalities of Lemmas~\ref{PL1} and~\ref{LM}, we show in
Lemma~\ref{iteration} that both estimates remain valid with
$p$ replaced by $7p/6$. Iteration yields uniform
$L^p(\Omega)$ bounds for $u$ for every $1<p<\infty$.

Finally, we use a Moser-type iteration adapted from the
two-dimensional argument in \cite{Winkler-2024} and its
higher-dimensional extension in \cite{Le2026JDE} to obtain a uniform  $L^\infty$ bound of $u$.

\paragraph{Organization of the paper.}
Section~\ref{S2} collects several auxiliary inequalities used in subsequent sections. In Section~\ref{S3}, we define the notion of a weak solution, introduce the
regularized problem, and derive preliminary a priori estimates. Section~\ref{S4} establishes the entropy estimate, which we use in Section~\ref{S5} to obtain uniform $L^p$ bounds for
every $p>1$. In Section~\ref{S6}, we derive uniform $L^\infty$
bounds and complete the proofs of the main results.
\section{Some interpolation results and an elementary inequality} \label{S2}
In this section, we shall introduce several functional inequalities that will be applied frequently in subsequent sections. Let us begin with the following basic interpolation result.

\begin{lemma}\label{PL1}
    Let $\Omega \subset \mathbb{R}^n$ with $n \geq 3$ be a smoothly bounded domain, and suppose that $p>0$. There exists $C=C( p, \Omega)>0$ such that
    \begin{align} \label{PL1-1}
        \left \|f^{p+1}g \right \|_{L^{\frac{n}{n-2}}(\Omega)} \leq C \int_\Omega f^{p-1} g|\nabla f|^2 + C \int_\Omega f^{p+1} \frac{|\nabla g|^2}{g} +C \cdot \left \{ \int_\Omega f \right \}^p  \cdot\left \{ \int_\Omega fg \right \}
    \end{align}
    for all $f\in C^1(\Bar{\Omega})$ and $g\in C^1(\Bar{\Omega})$ such that $f>0$ and $g>0$ in $\Bar{\Omega}$.
\end{lemma}
\begin{proof}
    By the Sobolev embedding $W^{1,2}(\Omega) \hookrightarrow L^{\frac{2n}{n-2}}(\Omega)$ and H\"older's inequality, we can find $c_1>0$ and $c_2>0$ such that
    \begin{align*}
        \left \|f^{p+1}g \right \|_{L^{\frac{n}{n-2}}(\Omega)} &= \left \|f^{\frac{p+1}{2}}g^\frac{1}{2} \right \|_{L^{\frac{2n}{n-2}}(\Omega)}^2 \notag \\
        &\leq c_1 \left \| \nabla \left ( f^{\frac{p+1}{2}}g^\frac{1}{2} \right ) \right \|_{L^2(\Omega)}^2+c_1 \left \{ \int_\Omega f g^{\frac{1}{p+1}} \right \}^{p+1}  \notag \\
        &\leq c_2 \int_\Omega f^{p-1} g|\nabla f|^2 + c_2 \int_\Omega f^{p+1} \frac{|\nabla g|^2}{g} +c_1 \cdot \left \{ \int_\Omega f \right \}^p  \cdot\left \{ \int_\Omega fg \right \},
    \end{align*}
    which implies \eqref{PL1-1} and concludes the proof.

\end{proof}
As a consequence of the preceding lemma, we derive the
following interpolation inequality, which will play a
crucial role in establishing uniform $L^p(\Omega)$ bounds
for $u_\varepsilon$ for arbitrary $p>1$. This inequality
is motivated by a related estimate established in
\cite[Lemma~2.3]{Le2026JDE}. Here, we present an alternative
and more concise proof that removes the dimensional
restriction $n<6$ imposed therein, thereby extending the
validity of the estimate to arbitrary dimensions $n\geq 3$.

\begin{lemma} \label{LM}
Let $\Omega \subset \mathbb{R}^n$ with $n \geq 3$ be a smoothly bounded domain, and let $M>0$ and $p \geq 1$. There exists $C=C(M,p)>0$ such that the inequality
    \begin{align} \label{LM-1}
        \int_\Omega f^{1+\frac{4}{n}p}g \leq C \int_\Omega f^{\frac{2p}{n}-1}g |\nabla f|^2 +C \int_\Omega f \frac{|\nabla g|^4}{g^3} +C \int_\Omega f g
    \end{align}
    holds for all $f\in C^1(\Bar{\Omega})$ and $g \in C^1(\Bar{\Omega})$ such that $f>0$ and $g>0$ in $\Bar{\Omega}$ and $\int_\Omega f^p \leq M$.
\end{lemma}
\begin{proof}
Applying H\"older's inequality and Lemma \ref{PL1}, we can find $c_1>0$ such that
 \begin{align} \label{LM.1}
     \int_\Omega f^{1+\frac{4p}{n}}g &\leq \left \{ \int_\Omega f^p \right \}^\frac{2}{n} \cdot \left \{ \int_\Omega \left ( f^{1+\frac{2p}{n}}g \right )^\frac{n}{n-2} \right \}^\frac{n-2}{n} \notag \\
     &\leq M^\frac{2}{n} \left \| f^{1+\frac{2p}{n}}g  \right \|_{L^{\frac{n}{n-2}}(\Omega)} \notag \\
     &\leq c_1 \int_\Omega f^{\frac{2p}{n}-1}g |\nabla f|^2 +c_1 \int_\Omega f^{1+\frac{2p}{n}} \frac{|\nabla g|^2}{g} +c_1 \int_\Omega f g.
 \end{align}
 An application of Young's inequality gives
 \begin{align} \label{LM.2}
     c_1 \int_\Omega f^{1+\frac{2p}{n}} \frac{|\nabla g|^2}{g} \leq \frac{1}{2} \int_\Omega f^{1+\frac{4p}{n}}g +\frac{c_1^2}{2}\int_\Omega f \frac{|\nabla g|^4}{g^3}.
 \end{align}
 Inserting \eqref{LM.2} into \eqref{LM.1}, we obtain
 \begin{align*}
       \int_\Omega f^{1+\frac{4p}{n}}g &\leq 2c_1 \int_\Omega f^{\frac{2p}{n}-1}g |\nabla f|^2 +c_1^2 \int_\Omega f \frac{|\nabla g|^4}{g^3} +2c_1 \int_\Omega f g,
 \end{align*}
which implies \eqref{LM-1} with $C= \max \left \{2c_1,c_1^2 \right \}$ and completes the proof.
\end{proof}
The following lemma plays a vital role in establishing the $L^\infty$ boundedness of solutions to the system \eqref{1}.
\begin{lemma} \label{Moser}
    Let $\Omega \subset \mathbb{R}^3$ be a smoothly bounded domain, and let $p_*>3$. Then there exist $\kappa=\kappa(p_*)>0$ and $K=K(p_*)>0$ such that for any choice of $p\geq p_*$ and $\eta \in (0,1]$, the inequality
    \begin{align} \label{Moser-1}
        \int_\Omega f^{p+1}g &\leq \eta \int_\Omega f^{p-1}g |\nabla f|^2+ \eta \cdot \left \{ \int_\Omega f^{\frac{p}{2}} \right \}^{\frac{2(p+1)}{p}} \cdot \int_\Omega \frac{|\nabla g|^{8}}{g^{7}} \notag \\
        &\quad+K\eta ^{-\kappa}p^{2 \kappa} \cdot \left \{ \int_\Omega f^{\frac{p}{2}} \right \}^2 \cdot \int_\Omega fg
    \end{align}
    holds for all positive functions $f \in C^1(\Bar{\Omega})$ and $g \in C^1(\Bar{\Omega})$.
\end{lemma}
\begin{proof}
    This lemma is an immediate consequence of Lemma 2.6 in \cite{Le2026JDE} with $n=3$.
\end{proof}

For the Moser-type iteration used to establish the uniform boundedness of solutions, we will need the following elementary inequality, proved in \cite[Lemma~6.3]{Winkler-2024}.

\begin{lemma} \label{MW}
    Let $a \geq 1$, $b \geq 1$, and $d \geq 0$, and let $(M_k)_{k \in \mathbb{N}} \subset [1, \infty)$ be such that
    \begin{align*}
        M_k \leq a^{2^k}+ b^k M_{k-1}^{2+\frac{d}{2^k}}  \qquad \text{for all }k \geq 1.
    \end{align*}
    Then
    \begin{align*}
        \liminf_{k \to \infty} M_k^{\frac{1}{2^k}} \leq \left ( 2\sqrt{2} b^3a^{1+\frac{d}{2}}M_0 \right)^{e^\frac{d}{2}}.
    \end{align*}
\end{lemma}

\section{Weak solutions, local existence for the regularized systems, and a priori estimates} \label{S3}

Let us begin this section by introducing the concept of a global weak solution of the system \eqref{1}.

\begin{definition} \label{Def}
Let $\Omega \subset \mathbb{R}^3$ be a bounded domain with smooth boundary, and let $\chi > 0$ and $\ell \geq 0$. Assume that $u_0 \in L^1(\Omega)$ and $v_0 \in L^\infty(\Omega)$ satisfy $u_0 \geq 0$ and $v_0 \geq 0$. By a global weak solution $(u, v)$ of \eqref{1}, we mean a pair $(u, v)$ of nonnegative functions satisfying
\begin{align} \label{Def.1}
&u \in L^1_{{loc}}(\Omega \times [0, \infty)) \quad \text{and} \quad
v \in L^\infty_{{loc}}(\Omega \times [0, \infty)) \cap L^1_{{loc}}([0, \infty); W^{1,1}(\Omega))
\end{align}
and
\begin{align} \label{Def.2}
&u^2  \in L^1_{{loc}}([0,\infty); W^{1,1}(\Omega)) \quad \text{and} \quad
u^2 \nabla v \in L^1_{{loc}}(\Omega \times [0, \infty); \mathbb{R}^n).
\end{align}
Moreover, for each $\phi \in C_0^\infty(\Omega \times [0, \infty))$, we have
\begin{align} \label{Def.3}
-\int_0^\infty \int_\Omega u \phi_t - \int_\Omega u_0 \phi(\cdot, 0)
&= -\frac{1}{2} \int_0^\infty \int_\Omega  v \nabla u^2 \cdot \nabla \phi + \chi \int_0^\infty \int_\Omega u^2 v \nabla v \cdot \nabla \phi + {\ell \int_0^\infty \int_\Omega uv \phi}
\end{align}
 and 
\begin{align} \label{Def.4}
\int_0^\infty \int_\Omega v \phi_t + \int_\Omega v_0 \phi(\cdot, 0)
= \int_0^\infty \int_\Omega \nabla v \cdot \nabla \phi + \int_0^\infty \int_\Omega u v \phi.
\end{align}

\end{definition}

With the aim of constructing weak solutions to \eqref{1} in the sense of Definition~\ref{Def}, we adopt an approximation scheme inspired by \cite{Li+Winkler} and \cite{Winkler2022NA}. To this end, we introduce the following regularized system
\begin{equation} \label{2}
\begin{cases}
    u_{\varepsilon t} = \nabla \cdot (u_\varepsilon v_\varepsilon \nabla u_\varepsilon) - \chi \nabla \cdot (u_\varepsilon^2 v_\varepsilon \nabla v_\varepsilon) + \ell u_\varepsilon v_\varepsilon, \qquad & x \in \Omega, \ t>0, \\[4pt]
    v_{\varepsilon t} = \Delta v_\varepsilon - u_\varepsilon v_\varepsilon, \qquad & x \in \Omega, \ t>0, \\[4pt]
    \dfrac{\partial u_\varepsilon}{\partial \nu} = \dfrac{\partial v_\varepsilon}{\partial \nu} = 0, \qquad & x \in \partial\Omega, \ t>0, \\[4pt]
    u_\varepsilon(x,0) = u_0(x) + \varepsilon, \qquad v_\varepsilon(x,0) = v_0(x), \qquad & x \in \Omega,
\end{cases}
\end{equation}
for $\varepsilon \in (0,1)$.

The following lemma asserts the local existence of classical solutions to \eqref{2} as well as the corresponding extensibility criterion.

\begin{lemma} \label{local}
    Let $\Omega \subset \mathbb{R}^3$ be a smoothly bounded domain, let $\chi>0$ and $\ell \geq 0$, and assume \eqref{ini}. Then, for each $\varepsilon \in (0,1)$, there exist $T_{\rm max, \varepsilon} \in (0,\infty]$ and at least one pair $(u_\varepsilon, v_\varepsilon)$ of functions with the regularity
    \begin{equation} \label{local-1}
        \begin{cases}
            u_\varepsilon \in C^0 \left ( \Bar{\Omega}\times [0,T_{\rm max, \varepsilon}) \right ) \cap C^{2,1} \left ( {\Omega}\times (0,T_{\rm max, \varepsilon}) \right ) \\
              v_\varepsilon \in C^0 \left ( \Bar{\Omega}\times [0,T_{\rm max, \varepsilon}) \right ) \cap C^{2,1} \left ( {\Omega}\times (0,T_{\rm max, \varepsilon}) \right )
        \end{cases}
    \end{equation}
    such that $u_\varepsilon>0$ and $v_\varepsilon >0 $ in $\Bar{\Omega}\times (0,T_{\rm max, \varepsilon })$. The pair $(u_\varepsilon, v_\varepsilon )$ solves \eqref{2} in the classical sense and satisfies the extensibility criterion
    \begin{align} \label{local-2}
        \text{if }T_{\rm max, \varepsilon}< \infty, \quad \text{then }\quad \limsup_{t \to T_{\rm max, \varepsilon}} \left \|u_\varepsilon(\cdot,t) \right \|_{L^\infty(\Omega)} = \infty.
    \end{align}
    Moreover, this solution satisfies
    \begin{align} \label{local-3}
        \int_\Omega u_{0 } \leq \int_\Omega u_{\varepsilon }(\cdot,t) \leq \int_\Omega u_0 + \ell \int_\Omega v_0+|\Omega| \qquad \text{for all }t \in (0,T_{\rm max, \varepsilon}) \quad \text{and } \varepsilon \in (0,1)
    \end{align}
    and
    \begin{align} \label{local-4}
        \left \| v_{\varepsilon} (\cdot,t) \right \|_{L^\infty(\Omega)} \leq \left \| v_\varepsilon(\cdot,t_0) \right \|_{L^\infty(\Omega)} \qquad \text{for all } t_0 \geq 0, t \in (t_0,T_{\rm max, \varepsilon}) \quad \text{and } \varepsilon \in (0,1)
    \end{align}
     as well as
     \begin{align} \label{local-5}
        \int_{t_0}^{T_{\rm max, \varepsilon}} \int_\Omega u_\varepsilon v_\varepsilon  \leq  \int_\Omega v_\varepsilon( \cdot,t_0)  \qquad \text{for all }t_0 \geq 0 \quad \text{and } \varepsilon \in (0,1).
    \end{align}
\end{lemma}

\begin{proof}
All the assertions follow by adapting the argument in the proof of Lemma~2.1 of \cite{Winkler2022NA} to the present setting.
\end{proof}

In the next lemma, we establish several estimates for solutions of \eqref{2} that we will use in subsequent sections.

\begin{lemma}\label{local-5'}
  Let $\Omega \subset \mathbb{R}^3$ be a bounded convex domain with smooth boundary, and let $\chi>0$ and $\ell \geq 0$. There exists $C>0$ such that
  \begin{align}\label{local-5'-1}
     \int_0^{T_{\rm max, \varepsilon}} \int_\Omega v_\varepsilon |\nabla v_\varepsilon|^2 \leq C \qquad \text{for all }\varepsilon \in (0,1),
  \end{align}
   \begin{align}
       \label{local-5'-2}
     \int_0^{T_{\rm max, \varepsilon}} \int_\Omega v_\varepsilon \frac{|\nabla u_\varepsilon|^2}{u_\varepsilon} \leq C \qquad \text{for all }\varepsilon \in (0,1),
  \end{align}
  and
     \begin{align}\label{local-5'-3}
     \int_0^{T_{\rm max, \varepsilon}} \int_\Omega u_\varepsilon \frac{|\nabla v_\varepsilon|^2}{v_\varepsilon} \leq C \qquad \text{for all }\varepsilon \in (0,1).
  \end{align}
\end{lemma}
\begin{proof}
    By multiplying the second equation of \eqref{2} by $v_\varepsilon^2$ and integrating by parts, we obtain
    \begin{align*}
       \frac{1}{3} \frac{d}{dt}\int_\Omega v_\varepsilon^3 +2 \int_\Omega v_\varepsilon |\nabla v_\varepsilon|^2 &= - \int_\Omega u_\varepsilon v_\varepsilon^3 \notag \\
       &\leq 0 \qquad \text{for all }t\in (0,T_{\rm max, \varepsilon}) \quad \text{and }\varepsilon \in (0,1).
    \end{align*}
    Integrating this over time and noting that $v_\varepsilon>0$, we obtain
    \begin{align*}
        2 \int_0^{T_{\rm max, \varepsilon}} \int_\Omega v_\varepsilon |\nabla v_\varepsilon|^2 \leq \frac{1}{3} \int_\Omega v_0^3 \qquad \text{for all }\varepsilon \in (0,1),
    \end{align*}
    which implies \eqref{local-5'-1}. By multiplying the first equation of \eqref{2} by $-{u_\varepsilon^{-1}}$ and integrating by parts, we obtain
    \begin{align} \label{LL1.1}
        -\frac{d}{dt} \int_\Omega \ln u_\varepsilon &= - \int_\Omega u_\varepsilon^{-1} \left ( \nabla (u_\varepsilon v_\varepsilon \nabla u_\varepsilon ) - \chi \nabla \cdot (u_\varepsilon^2 v_\varepsilon \nabla v_\varepsilon) + \ell u_\varepsilon v_\varepsilon \right ) \notag \\
        &=- \int_\Omega  v_\varepsilon  \frac{|\nabla u_\varepsilon|^2}{u_\varepsilon} + \chi \int_\Omega v_\varepsilon \nabla u_\varepsilon \cdot \nabla v_\varepsilon - \ell \int_\Omega v_\varepsilon
    \end{align}
    for all $t\in (0,T_{\rm max, \varepsilon})$ and $\varepsilon \in (0,1)$. Direct calculations show that
    \begin{align} \label{LL1.2}
        \frac{1}{2} \frac{d}{dt} \int_\Omega |\nabla v_\varepsilon|^2 &= \int_\Omega \nabla v_\varepsilon \cdot \nabla (\Delta v_\varepsilon - u_\varepsilon v_\varepsilon) \notag \\
        &=- \int_\Omega |\Delta v_\varepsilon|^2 - \int_\Omega u_\varepsilon |\nabla v_\varepsilon|^2- \int_\Omega v_\varepsilon \nabla u_\varepsilon \cdot \nabla v_\varepsilon
    \end{align}
        for all $t\in (0,T_{\rm max, \varepsilon})$ and $\varepsilon \in (0,1)$.
        Combining \eqref{LL1.1} and \eqref{LL1.2}, we arrive at
        \begin{align*}
           \frac{d}{dt} \left \{  -\int \ln u_\varepsilon(\cdot,t) + \frac{\chi}{2} \int_\Omega |\nabla v_\varepsilon(\cdot,t)|^2 \right \} + \int_\Omega  v_\varepsilon  \frac{|\nabla u_\varepsilon|^2}{u_\varepsilon} \leq 0
        \end{align*}
         for all $t\in (0,T_{\rm max, \varepsilon})$ and $\varepsilon \in (0,1)$. Integrating this over time, we infer that
         \begin{align*}
             \int_0^t \int_\Omega  v_\varepsilon  \frac{|\nabla u_\varepsilon|^2}{u_\varepsilon} &\leq \int_\Omega \ln u_\varepsilon(\cdot,t) - \int_\Omega \ln (u_0+\varepsilon) + \frac{\chi}{2} \int_\Omega |\nabla v_0|^2 \notag \\
             &\leq \int_\Omega u_0 +\ell \int_\Omega v_0+|\Omega| - \int_\Omega \ln u_0 +\frac{\chi}{2} \int_\Omega |\nabla v_0|^2
         \end{align*}
         for all $t\in (0,T_{\rm max, \varepsilon})$ and $\varepsilon \in (0,1)$, which entails \eqref{local-5'-2}. Now, using the second equation of \eqref{2}, integrating by parts, and applying the identity \(\nabla v_\varepsilon\cdot\nabla\Delta v_\varepsilon=\frac{1}{2}\Delta|\nabla v_\varepsilon|^2-|D^2v_\varepsilon|^2\), we obtain
\begin{align*}
\frac{1}{2}\frac{d}{dt}\int_\Omega \frac{|\nabla v_\varepsilon|^2}{v_\varepsilon}
&= \int_\Omega \frac{1}{v_\varepsilon}\nabla v_\varepsilon\cdot\nabla\{\Delta v_\varepsilon-u_\varepsilon v_\varepsilon\}
-\frac{1}{2}\int_\Omega \frac{1}{v_\varepsilon^2}|\nabla v_\varepsilon|^2\cdot\{\Delta v_\varepsilon-u_\varepsilon v_\varepsilon\}\\
&= \int_\Omega \frac{1}{v_\varepsilon}\nabla v_\varepsilon\cdot\nabla\Delta v_\varepsilon
-\int_\Omega \frac{u_\varepsilon}{v_\varepsilon}|\nabla v_\varepsilon|^2
-\int_\Omega \nabla u_\varepsilon\cdot\nabla v_\varepsilon\\
&\quad -\frac{1}{2}\int_\Omega \frac{1}{v_\varepsilon^2}|\nabla v_\varepsilon|^2\cdot\Delta v_\varepsilon
+\frac{1}{2}\int_\Omega \frac{u_\varepsilon}{v_\varepsilon}|\nabla v_\varepsilon|^2\\
&= \int_\Omega \frac{1}{v_\varepsilon}\nabla v_\varepsilon\cdot\nabla\Delta v_\varepsilon
-\frac{1}{2}\int_\Omega \frac{1}{v_\varepsilon^2}|\nabla v_\varepsilon|^2\cdot\Delta v_\varepsilon
-\frac{1}{2}\int_\Omega \frac{u_\varepsilon}{v_\varepsilon}|\nabla v_\varepsilon|^2
-\int_\Omega \nabla u_\varepsilon\cdot\nabla v_\varepsilon\\
&= \frac{1}{2}\int_\Omega \frac{1}{v_\varepsilon}\Delta|\nabla v_\varepsilon|^2
-\int_\Omega \frac{1}{v_\varepsilon}|D^2v_\varepsilon|^2
+\frac{1}{2}\int_\Omega \nabla\left(\frac{|\nabla v_\varepsilon|^2}{v_\varepsilon^2}\right)\cdot\nabla v_\varepsilon\\
&\quad -\frac{1}{2}\int_\Omega \frac{u_\varepsilon}{v_\varepsilon}|\nabla v_\varepsilon|^2
-\int_\Omega \nabla u_\varepsilon\cdot\nabla v_\varepsilon\\
&= \frac{1}{2}\int_{\partial\Omega}\frac{1}{v_\varepsilon}\frac{\partial|\nabla v_\varepsilon|^2}{\partial\nu}
+\int_\Omega \frac{1}{v_\varepsilon^2}\nabla v_\varepsilon\cdot\nabla|\nabla v_\varepsilon|^2
-\int_\Omega \frac{1}{v_\varepsilon}|D^2v_\varepsilon|^2
-\int_\Omega \frac{|\nabla v_\varepsilon|^4}{v_\varepsilon^3}\\
&\quad -\frac{1}{2}\int_\Omega \frac{u_\varepsilon}{v_\varepsilon}|\nabla v_\varepsilon|^2
-\int_\Omega \nabla u_\varepsilon\cdot\nabla v_\varepsilon
\end{align*}
for all $t\in (0,T_{\rm max, \varepsilon})$ and $\varepsilon \in (0,1)$. Making use of the identity
\begin{equation*}
|D^2v_\varepsilon|^2
=v_\varepsilon^2|D^2\ln v_\varepsilon|^2
+\frac{1}{v_\varepsilon}\nabla v_\varepsilon\cdot\nabla|\nabla v_\varepsilon|^2
-\frac{1}{v_\varepsilon^2}|\nabla v_\varepsilon|^4,
\end{equation*}
we obtain
\begin{equation} \label{local-5'.1}
\frac{1}{2}\frac{d}{dt}\int_\Omega \frac{|\nabla v_\varepsilon|^2}{v_\varepsilon}
+\int_\Omega v_\varepsilon|D^2\ln v_\varepsilon|^2
+\frac{1}{2}\int_\Omega \frac{u_\varepsilon}{v_\varepsilon}|\nabla v_\varepsilon|^2
=\frac{1}{2}\int_{\partial\Omega}\frac{1}{v_\varepsilon}\frac{\partial|\nabla v_\varepsilon|^2}{\partial\nu}
-\int_\Omega \nabla u_\varepsilon\cdot\nabla v_\varepsilon
\end{equation}
for all \(t\in(0,T_{\max,\varepsilon})\) and $\varepsilon \in (0,1)$.  Since $\Omega$ is convex, we have
    \begin{align}  \label{local-5'.2}
       \frac{1}{2}\int_{\partial\Omega}\frac{1}{v_\varepsilon}\frac{\partial|\nabla v_\varepsilon|^2}{\partial\nu} \le 0,
    \end{align}
    because
    $ \frac{\partial|\nabla v_\varepsilon|^2}{ \partial \nu }\le 0$ on
    $\partial\Omega\times(0,T_{\mathrm{max},\varepsilon})$
    (see \cite{Lion}). An application of Young's inequality yields
    \begin{align} \label{local-5'.3}
        -\int_\Omega \nabla u_\varepsilon\cdot\nabla v_\varepsilon \leq \frac{1}{4} \int_\Omega \frac{u_\varepsilon}{v_\varepsilon} |\nabla v_\varepsilon|^2 + \int_\Omega \frac{v_\varepsilon}{u_\varepsilon}|\nabla u_\varepsilon|^2.
    \end{align}
    Combining \eqref{local-5'.1}, \eqref{local-5'.2}, and \eqref{local-5'.3}, we arrive at
    \begin{align*}
       \frac{d}{dt}\int_\Omega \frac{|\nabla v_\varepsilon|^2}{v_\varepsilon}
+\frac{1}{2}\int_\Omega \frac{u_\varepsilon}{v_\varepsilon}|\nabla v_\varepsilon|^2 & \leq 2\int_\Omega \frac{v_\varepsilon}{u_\varepsilon}|\nabla u_\varepsilon|^2 \qquad \text{for all }t\in (0,T_{\rm max, \varepsilon}) \quad \text{and }\varepsilon \in (0,1).
    \end{align*}
    Integrating this over time and applying \eqref{local-5'-2}, we can find $C>0$ such that
    \begin{align*}
        \frac{1}{2} \int_0^{T_{\rm max,\varepsilon}} \int_\Omega \frac{u_\varepsilon}{v_\varepsilon}|\nabla v_\varepsilon|^2 &\leq  \int_\Omega \frac{|\nabla v_0|^2}{v_0} +2 \int_0^{T_{\rm max,\varepsilon}} \int_\Omega \frac{v_\varepsilon}{u_\varepsilon}|\nabla u_\varepsilon|^2 \notag \\
        &\leq C \qquad \text{for all }\varepsilon \in (0,1),
    \end{align*}
    which proves \eqref{local-5'-3} and concludes the proof.
\end{proof}

\section{Boundedness of the entropy functional} \label{S4}
In this section, we derive the key a priori estimates underlying
the $L^p$ boundedness of solutions for arbitrary $p>1$, which
will be established in Section~\ref{S5}. To this end, we
introduce the entropy functional
\begin{align}
    F_\varepsilon(t)
    := \int_\Omega u_\varepsilon \ln u_\varepsilon
    - \chi \int_\Omega u_\varepsilon v_\varepsilon
    + a \int_\Omega \frac{|\nabla v_\varepsilon|^4}
    {v_\varepsilon^3}
\end{align}
for $t\in(0,T_{\rm max,\varepsilon})$ and
$\varepsilon\in(0,1)$, where $a>0$ is to be chosen
sufficiently small. Our primary objective is to establish
a uniform-in-time upper bound for $F_\varepsilon$,
independent of $\varepsilon$.

The following lemma reveals a simple yet crucial observation
concerning the first two terms of $F_\varepsilon$.
More precisely, when we differentiate their sum with respect
to time, the contributions from the nonlinear diffusion and
the nutrient-taxis term naturally combine to yield the
dissipative term
\[
    -\int_\Omega v_\varepsilon
    \left|\nabla u_\varepsilon
    -\chi u_\varepsilon\nabla v_\varepsilon\right|^2.
\]
The main advantage of this structure is that it eliminates
the need to estimate the nutrient-taxis term separately,
thereby reducing the principal difficulty to controlling
the integral $\int_\Omega u_\varepsilon^2 v_\varepsilon$.

\begin{lemma} \label{LGPT}
For any $t\in (0,T_{\rm max, \varepsilon})$ and $\varepsilon \in (0,1)$, we have
\begin{align} \label{LGPT-1}
     \frac{d}{dt} \int_\Omega (u_\varepsilon \ln u_\varepsilon - \chi u_\varepsilon v_\varepsilon )  &\leq - \int_\Omega v_\varepsilon \left | \nabla u_\varepsilon - \chi u_\varepsilon \nabla v_\varepsilon \right |^2  +  \chi \int_\Omega v_\varepsilon \frac{|\nabla u_\varepsilon|^2}{u_\varepsilon} + \chi \int_\Omega u_\varepsilon \frac{|\nabla v_\varepsilon|^2}{v_\varepsilon} \notag \\
     &\quad+  (\chi +\ell) \int_\Omega u^2_\varepsilon v_\varepsilon+ \ell \int_\Omega u_\varepsilon v_\varepsilon.
\end{align}

\end{lemma}

\begin{proof}
    Direct calculations show that
    \begin{align} \label{LGPT.1}
        \frac{d}{dt} \int_\Omega (u_\varepsilon \ln u_\varepsilon - \chi u_\varepsilon v_\varepsilon ) &= \int_\Omega (\ln u_\varepsilon +1- \chi v_\varepsilon)u_{\varepsilon t}  - \chi \int_\Omega v_{\varepsilon t} u_\varepsilon \notag \\
        &= I_1+I_2.
    \end{align}
    Using the first equation of \eqref{2}, integrating by parts, and applying an elementary inequality, we obtain
    \begin{align}\label{LGPT.2}
        I_1 &= \int_\Omega (\ln u_\varepsilon +1- \chi v_\varepsilon) \left ( \nabla \cdot (u_\varepsilon v_\varepsilon \nabla u_\varepsilon  - \chi u_\varepsilon^2 v_\varepsilon \nabla v_\varepsilon) +\ell u_\varepsilon v_\varepsilon \right ) \notag \\
        &= - \int_\Omega v_\varepsilon \left | \nabla u_\varepsilon - \chi u_\varepsilon \nabla v_\varepsilon \right |^2  + \ell \int_\Omega u_\varepsilon \ln u_\varepsilon v_\varepsilon +\ell \int_\Omega u_\varepsilon v_\varepsilon -\chi \ell  \int_\Omega u_\varepsilon v_\varepsilon^2 \notag \\
        &\leq - \int_\Omega v_\varepsilon \left | \nabla u_\varepsilon - \chi u_\varepsilon \nabla v_\varepsilon \right |^2  + \ell  \int_\Omega u_\varepsilon^2 v_\varepsilon + \ell  \int_\Omega u_\varepsilon v_\varepsilon.
    \end{align}
    Using the second equation of \eqref{2}, integrating by parts, and applying Young's inequality, we obtain
    \begin{align}\label{LGPT.3}
        I_2 &= -\chi \int_\Omega u_\varepsilon (\Delta v_\varepsilon - u_\varepsilon v_\varepsilon) \notag \\
        &= \chi \int_\Omega \nabla u_\varepsilon \cdot \nabla v_\varepsilon + \chi \int_\Omega u^2_\varepsilon v_\varepsilon \notag \\
        &\leq \chi \int_\Omega v_\varepsilon \frac{|\nabla u_\varepsilon|^2}{u_\varepsilon} + \chi \int_\Omega u_\varepsilon \frac{|\nabla v_\varepsilon|^2}{v_\varepsilon} +  \chi \int_\Omega u^2_\varepsilon v_\varepsilon.
    \end{align}
    Finally, collecting \eqref{LGPT.1}, \eqref{LGPT.2}, and \eqref{LGPT.3}, we arrive at \eqref{LGPT-1} and complete the proof.
\end{proof}

We next derive two differential inequalities governing the
time evolution of certain singularly weighted integrals
involving the nutrient gradient. The key observation is that
the dissipative term
\[
    \int_\Omega v_\varepsilon
    \left|\nabla u_\varepsilon
    - \chi u_\varepsilon \nabla v_\varepsilon\right|^2
\]
arising in the preceding lemma can also be exploited to
control the time evolution of the last term in the entropy
functional $F_\varepsilon$. This observation plays a crucial
role in closing the entropy estimate.

\begin{lemma}\label{W}
    Let $\Omega\subset\mathbb{R}^3$ be a bounded convex domain with smooth boundary, and let $q\ge 2$. Then there exist positive constants $C_1(q)$, $C_2(q)$, $C_3$, and $C_4$ such that
    \begin{align}\label{W-1}
        \frac{d}{dt}\int_\Omega \frac{|\nabla v_\varepsilon|^q}{v_\varepsilon^{q-1}}
        +C_1(q)\int_\Omega \frac{|\nabla v_\varepsilon|^{q+2}}{v_\varepsilon^{q+1}}
        \le C_2(q)\int_\Omega u_\varepsilon^{\frac{q+2}{2}}v_\varepsilon
    \end{align}
    and
    \begin{align}\label{W-2}
        \frac{d}{dt}\int_\Omega \frac{|\nabla v_\varepsilon|^4}{v_\varepsilon^{3}}
        +C_3\int_\Omega \frac{|\nabla v_\varepsilon|^{6}}{v_\varepsilon^{5}}
        +C_3\int_\Omega u_\varepsilon\frac{|\nabla v_\varepsilon|^{4}}{v_\varepsilon^{3}}
        \le C_4\int_\Omega v_\varepsilon
        |\nabla u_\varepsilon- \chi u_\varepsilon\nabla v_\varepsilon|^{2}
    \end{align}
    for all $t\in(0,T_{\mathrm{max},\varepsilon})$ and all $\varepsilon\in(0,1)$.
\end{lemma}

\begin{proof}
    The estimate \eqref{W-1} is proved in Lemma~2.3 of \cite{Winkler-2024}. Thus, it remains to prove \eqref{W-2}. By the second equation in \eqref{2} and the identity
    \[
        \nabla v_\varepsilon\cdot\nabla\Delta v_\varepsilon
        =\frac12\Delta|\nabla v_\varepsilon|^2-|D^2v_\varepsilon|^2,
    \]
    we obtain, for every $t\in(0,T_{\mathrm{max},\varepsilon})$ and every $\varepsilon\in(0,1)$,
    \begin{align}\label{W.1}
        \frac{d}{dt}\int_\Omega \frac{|\nabla v_\varepsilon|^4}{v_\varepsilon^3}
        &=4\int_\Omega \frac{|\nabla v_\varepsilon|^2}{v_\varepsilon^3}
        \nabla v_\varepsilon\cdot\nabla(\Delta v_\varepsilon-u_\varepsilon v_\varepsilon)
        -3\int_\Omega \frac{|\nabla v_\varepsilon|^4}{v_\varepsilon^4}
        (\Delta v_\varepsilon-u_\varepsilon v_\varepsilon)\notag\\
        &=4\int_\Omega \frac{|\nabla v_\varepsilon|^2}{v_\varepsilon^3}
        \nabla v_\varepsilon\cdot\nabla\Delta v_\varepsilon
        -4\int_\Omega \frac{|\nabla v_\varepsilon|^2}{v_\varepsilon^3}
        \nabla v_\varepsilon\cdot\nabla(u_\varepsilon v_\varepsilon)\notag\\
        &\quad -3\int_\Omega \frac{|\nabla v_\varepsilon|^4}{v_\varepsilon^4}
        \Delta v_\varepsilon
        +3\int_\Omega u_\varepsilon\frac{|\nabla v_\varepsilon|^4}{v_\varepsilon^3}\notag\\
        &=2\int_\Omega \frac{|\nabla v_\varepsilon|^2}{v_\varepsilon^3}
        \Delta|\nabla v_\varepsilon|^2
        -4\int_\Omega \frac{|\nabla v_\varepsilon|^2|D^2v_\varepsilon|^2}{v_\varepsilon^3}
        -3\int_\Omega \frac{|\nabla v_\varepsilon|^4}{v_\varepsilon^4}
        \Delta v_\varepsilon\notag\\
        &\quad -4\int_\Omega \frac{|\nabla v_\varepsilon|^2}{v_\varepsilon^3}
        \nabla v_\varepsilon\cdot\nabla(u_\varepsilon v_\varepsilon)
        +3\int_\Omega u_\varepsilon\frac{|\nabla v_\varepsilon|^4}{v_\varepsilon^3}\notag\\
        &=2\int_\Omega \frac{|\nabla v_\varepsilon|^2}{v_\varepsilon^3}
        \frac{\partial|\nabla v_\varepsilon|^2}{\partial\nu}
        -2\int_\Omega \frac{|\nabla|\nabla v_\varepsilon|^2|^2}{v_\varepsilon^3}
        -4\int_\Omega \frac{|\nabla v_\varepsilon|^2|D^2v_\varepsilon|^2}{v_\varepsilon^3}\notag\\
        &\quad +12\int_\Omega \frac{|\nabla v_\varepsilon|^2}{v_\varepsilon^4}
        \nabla|\nabla v_\varepsilon|^2\cdot\nabla v_\varepsilon
        -12\int_\Omega \frac{|\nabla v_\varepsilon|^6}{v_\varepsilon^5}\notag\\
        &\quad -4\int_\Omega \frac{|\nabla v_\varepsilon|^2}{v_\varepsilon^3}
        \nabla v_\varepsilon\cdot\nabla(u_\varepsilon v_\varepsilon)
        +3\int_\Omega u_\varepsilon\frac{|\nabla v_\varepsilon|^4}{v_\varepsilon^3}.
    \end{align}
    Since $\Omega$ is convex, we have
    \begin{align}\label{W.2}
        2\int_\Omega \frac{|\nabla v_\varepsilon|^2}{v_\varepsilon^3}
        \frac{\partial|\nabla v_\varepsilon|^2}{\partial\nu}\le 0,
    \end{align}
    because
    $ \frac{\partial|\nabla v_\varepsilon|^2}{ \partial \nu }\le 0$ on
    $\partial\Omega\times(0,T_{\mathrm{max},\varepsilon})$
    (see \cite{Lion}).
    Using the identity
    \[
        |D^2v_\varepsilon|^2
        =v_\varepsilon^2|D^2\log v_\varepsilon|^2
        +\frac1{v_\varepsilon}\nabla v_\varepsilon\cdot\nabla|\nabla v_\varepsilon|^2
        -\frac{|\nabla v_\varepsilon|^4}{v_\varepsilon^2},
    \]
    we infer that
    \begin{align}\label{W.3}
        &-2\int_\Omega \frac{|\nabla|\nabla v_\varepsilon|^2|^2}{v_\varepsilon^3}
        -4\int_\Omega \frac{|\nabla v_\varepsilon|^2|D^2v_\varepsilon|^2}{v_\varepsilon^3}
        +12\int_\Omega \frac{|\nabla v_\varepsilon|^2}{v_\varepsilon^4}
        \nabla|\nabla v_\varepsilon|^2\cdot\nabla v_\varepsilon
        -12\int_\Omega \frac{|\nabla v_\varepsilon|^6}{v_\varepsilon^5}\notag\\
        &=-2\int_\Omega \frac{|\nabla|\nabla v_\varepsilon|^2|^2}{v_\varepsilon^3}
        -4\int_\Omega \frac{|\nabla v_\varepsilon|^2|D^2\log v_\varepsilon|^2}{v_\varepsilon}
        +8\int_\Omega \frac{|\nabla v_\varepsilon|^2}{v_\varepsilon^4}
        \nabla|\nabla v_\varepsilon|^2\cdot\nabla v_\varepsilon
        -8\int_\Omega \frac{|\nabla v_\varepsilon|^6}{v_\varepsilon^5}\notag\\
        &=-2\int_\Omega \frac1{v_\varepsilon^3}
        \left|\nabla|\nabla v_\varepsilon|^2
        -\frac{2}{v_\varepsilon}|\nabla v_\varepsilon|^2\nabla v_\varepsilon\right|^2
        -4\int_\Omega \frac{|\nabla v_\varepsilon|^2|D^2\log v_\varepsilon|^2}{v_\varepsilon}\notag\\
        &\le -4\int_\Omega \frac{|\nabla v_\varepsilon|^2|D^2\log v_\varepsilon|^2}{v_\varepsilon}\notag\\
        &\le -\frac{4}{(4+\sqrt2)^2}
        \int_\Omega \frac{|\nabla v_\varepsilon|^6}{v_\varepsilon^5}.
    \end{align}
    Here the last inequality follows from Lemma~3.3 of \cite{WinklerDCDSB}, which gives
    \[
        \int_\Omega \frac{|\nabla v_\varepsilon|^6}{v_\varepsilon^5}
        \le (4+\sqrt2)^2
        \int_\Omega \frac{|\nabla v_\varepsilon|^2|D^2\log v_\varepsilon|^2}{v_\varepsilon}.
    \]
    Next, an application of Young's inequality yields
    \begin{align}\label{W.4}
        &-4\int_\Omega \frac{|\nabla v_\varepsilon|^2}{v_\varepsilon^3}
        \nabla v_\varepsilon\cdot\nabla(u_\varepsilon v_\varepsilon)
        +3\int_\Omega u_\varepsilon\frac{|\nabla v_\varepsilon|^4}{v_\varepsilon^3}\notag\\
        &=-4\int_\Omega \frac{|\nabla v_\varepsilon|^2}{v_\varepsilon^2}
        \nabla v_\varepsilon\cdot\nabla u_\varepsilon
        -\int_\Omega u_\varepsilon\frac{|\nabla v_\varepsilon|^4}{v_\varepsilon^3}\notag\\
        &=-4\int_\Omega \frac{|\nabla v_\varepsilon|^2}{v_\varepsilon^2}
        \nabla v_\varepsilon\cdot
        (\nabla u_\varepsilon- \chi u_\varepsilon\nabla v_\varepsilon)
        -4 \chi \int_\Omega u_\varepsilon\frac{|\nabla v_\varepsilon|^4}{v_\varepsilon^2}
        -\int_\Omega u_\varepsilon\frac{|\nabla v_\varepsilon|^4}{v_\varepsilon^3}\notag\\
        &\le \frac{2}{(4+\sqrt2)^2}
        \int_\Omega \frac{|\nabla v_\varepsilon|^6}{v_\varepsilon^5}
        +2(4+\sqrt2)^2\int_\Omega v_\varepsilon
        |\nabla u_\varepsilon- \chi  u_\varepsilon\nabla v_\varepsilon|^2
        -\int_\Omega u_\varepsilon\frac{|\nabla v_\varepsilon|^4}{v_\varepsilon^3}.
    \end{align}
    Combining \eqref{W.1}--\eqref{W.4}, we arrive at
    \[
        \frac{d}{dt}\int_\Omega \frac{|\nabla v_\varepsilon|^4}{v_\varepsilon^3}
        +\frac{2}{(4+\sqrt2)^2}\int_\Omega \frac{|\nabla v_\varepsilon|^6}{v_\varepsilon^5}
        +\frac{2}{(4+\sqrt2)^2}\int_\Omega u_\varepsilon
        \frac{|\nabla v_\varepsilon|^4}{v_\varepsilon^3}
        \le 2(4+\sqrt2)^2\int_\Omega v_\varepsilon
        |\nabla u_\varepsilon- \chi u_\varepsilon\nabla v_\varepsilon|^2
    \]
   for every $t\in(0,T_{\mathrm{max},\varepsilon})$ and every $\varepsilon\in(0,1)$, which finishes the proof.

\end{proof}

The following lemma provides the third ingredient needed to
establish a uniform upper bound for the entropy functional
$F_\varepsilon$. The key idea is to exploit the interpolation
inequality \eqref{LM-1} established in Lemma~\ref{LM} to
derive a stronger estimate involving the higher-order
weighted integral
\[
    \int_\Omega u_\varepsilon^{\frac{7}{3}}v_\varepsilon.
\]
The gain in the exponent from $2$ to $\frac{7}{3}$ is crucial,
as it allows us to control the term
$\int_\Omega u_\varepsilon^2 v_\varepsilon$ appearing in
Lemma~\ref{LGPT} by means of Young's inequality with an
arbitrarily small parameter.
\begin{lemma} \label{LMGPT}
    There exists $C>0$ such that
    \begin{align}\label{LMGPT-1}
        \int_\Omega u_\varepsilon^\frac{7}{3}v_\varepsilon \leq C \int_\Omega v_\varepsilon |\nabla u_\varepsilon - \chi u_\varepsilon \nabla v_\varepsilon |^2 +C \int_\Omega u_\varepsilon \frac{|\nabla v_\varepsilon|^4}{v_\varepsilon^3} +C\int_\Omega v_\varepsilon \frac{|\nabla u_\varepsilon|^2}{u_\varepsilon}+C \int_\Omega u_\varepsilon v_\varepsilon
    \end{align}
    for all $\varepsilon \in (0,1)$.
\end{lemma}

\begin{proof}
    In light of \eqref{local-3} and the estimate \eqref{LM-1} of Lemma~\ref{LM}, we can find $c_1>0$ such that
    \begin{align}\label{LMGPT.1}
        \int_\Omega u_\varepsilon^\frac{7}{3} v_\varepsilon  \leq c_1 \int_\Omega u_\varepsilon^\frac{-1}{3} v_\varepsilon |\nabla u_\varepsilon|^2 + c_1 \int_\Omega u_\varepsilon \frac{|\nabla v_\varepsilon|^4}{v_\varepsilon^3} +c_1 \int_\Omega u_\varepsilon v_\varepsilon
    \end{align}
    for all $\varepsilon \in (0,1)$. On the one hand, we have
    \begin{align}\label{LMGPT.2}
         c_1 \int_{\left \{ u_\varepsilon< 1 \right \}} u_\varepsilon^\frac{-1}{3} v_\varepsilon |\nabla u_\varepsilon|^2 \leq c_1 \int_{\Omega} u_\varepsilon^{-1} v_\varepsilon |\nabla u_\varepsilon|^2.
    \end{align}
    On the other hand, we use the Cauchy--Schwarz inequality and \eqref{local-4} to infer that
    \begin{align}\label{LMGPT.3}
         c_1 \int_{\left \{ u_\varepsilon \geq  1 \right \}} u_\varepsilon^\frac{-1}{3} v_\varepsilon |\nabla u_\varepsilon|^2 &\leq 2c_1 \int_{\left \{ u_\varepsilon \geq  1 \right \}} u_\varepsilon^{\frac{-1}{3}} v_\varepsilon |\nabla u_\varepsilon - \chi u_\varepsilon \nabla v_\varepsilon|^2 +2c_1 \chi^2 \int_\Omega u_\varepsilon^\frac{5}{3} v_\varepsilon |\nabla v_\varepsilon|^2 \notag \\
         &\leq 2c_1 \int_\Omega  v_\varepsilon |\nabla u_\varepsilon - \chi u_\varepsilon \nabla v_\varepsilon |^2 +c_2 \int_\Omega u_\varepsilon^\frac{5}{3} \frac{|\nabla v_\varepsilon|^2}{v_\varepsilon},
    \end{align}
    where $c_2= 2c_1 \chi^2 \left \| v_0 \right \|^2_{L^\infty(\Omega)}$. Applying Young's inequality, we can find $c_3>0$ such that
    \begin{align}\label{LMGPT.4}
        c_2 \int_\Omega u_\varepsilon^\frac{5}{3} \frac{|\nabla v_\varepsilon|^2}{v_\varepsilon} \leq \frac{1}{2} \int_\Omega u_\varepsilon^\frac{7}{3}v_\varepsilon +c_3 \int_\Omega u_\varepsilon \frac{|\nabla v_\varepsilon|^4}{v_\varepsilon^3}.
    \end{align}
    Collecting the estimates from \eqref{LMGPT.1} to \eqref{LMGPT.4}, we arrive at \eqref{LMGPT-1} and conclude the proof.
\end{proof}

In the following lemma, we combine the three ingredients
established above to derive a uniform-in-time upper bound
for the entropy functional $F_\varepsilon$, independent
of $\varepsilon$.

\begin{lemma} \label{L3} There exists $C>0$ such that
      \begin{align}
          \label{L3-1'}
         \int_\Omega \frac{|\nabla v_\varepsilon(\cdot,t)|^4}{v_\varepsilon^3(\cdot,t)} \leq C \qquad \text{for all }t\in (0,T_{\rm max, \varepsilon}) \quad \text{and }\varepsilon \in (0,1),
      \end{align}
    \begin{align}
        \label{L3-1}
        \int_0 ^{T_{\rm max, \varepsilon}} \int_\Omega u_{\varepsilon} \frac{|\nabla v_{\varepsilon}|^4}{v_{\varepsilon}^3} \leq C \qquad \text{for all } \varepsilon \in (0,1),
    \end{align}
    \begin{align}
        \label{L3-2}
         \int_0 ^{T_{\rm max, \varepsilon}} \int_\Omega v_{\varepsilon}|\nabla u_{\varepsilon} - \chi u_\varepsilon \nabla v_\varepsilon |^2 \leq C \qquad \text{for all } \varepsilon \in (0,1),
    \end{align}
    and
    \begin{align}\label{L3-3}
        \int_0 ^{T_{\rm max, \varepsilon}} \int_\Omega \frac{|\nabla v_\varepsilon|^6}{v_\varepsilon^5} \leq C \qquad \text{for all } \varepsilon \in (0,1).
    \end{align}
\end{lemma}

\begin{proof}
    By \eqref{LGPT-1} in Lemma~\ref{LGPT}, we have
    \begin{align} \label{L3.1}
     \frac{d}{dt} \int_\Omega (u_\varepsilon \ln u_\varepsilon - \chi u_\varepsilon v_\varepsilon )  &\leq - \int_\Omega v_\varepsilon \left | \nabla u_\varepsilon - \chi u_\varepsilon \nabla v_\varepsilon \right |^2  +  \chi \int_\Omega v_\varepsilon \frac{|\nabla u_\varepsilon|^2}{u_\varepsilon} + \chi \int_\Omega u_\varepsilon \frac{|\nabla v_\varepsilon|^2}{v_\varepsilon} \notag \\
     &\quad+  (\chi +\ell) \int_\Omega u^2_\varepsilon v_\varepsilon+ \ell \int_\Omega u_\varepsilon v_\varepsilon
\end{align}
for all $t\in (0,T_{\rm max,\varepsilon})$ and $\varepsilon \in (0,1)$. Using the estimate \eqref{W-2} in Lemma \ref{W}, we can find $c_1>0$ and $c_2>0$ such that
   \begin{align} \label{L3.2}
      c_1  \frac{d}{dt}\int_\Omega \frac{|\nabla v_\varepsilon|^4}{v_\varepsilon^{3}} + c_2\int_\Omega \frac{|\nabla v_\varepsilon|^{6}}{v_\varepsilon^{5}} + c_2\int_\Omega u_\varepsilon \frac{|\nabla v_\varepsilon|^{4}}{v_\varepsilon^{3}} \leq \frac{1}{2} \int_\Omega  v_\varepsilon|\nabla u_\varepsilon - \chi  u_\varepsilon \nabla v_\varepsilon |^{2}
    \end{align}
    for all $t\in (0,T_{\rm max,\varepsilon})$ and $\varepsilon \in (0,1)$. In view of \eqref{LMGPT-1} in Lemma~\ref{LMGPT}, we can find $c_3>0$ such that
    \begin{align*}
        \int_\Omega u_\varepsilon^\frac{7}{3}v_\varepsilon \leq c_3 \int_\Omega v_\varepsilon |\nabla u_\varepsilon - \chi u_\varepsilon \nabla v_\varepsilon |^2 +c_3 \int_\Omega u_\varepsilon \frac{|\nabla v_\varepsilon|^4}{v_\varepsilon^3} +c_3\int_\Omega v_\varepsilon \frac{|\nabla u_\varepsilon|^2}{u_\varepsilon}+c_3 \int_\Omega u_\varepsilon v_\varepsilon.
    \end{align*}
   Using this estimate and applying Young's inequality with $\eta =\min \left \{ \frac{1}{4c_3}, \frac{c_2}{2c_3} \right \}$, we obtain
    \begin{align} \label{L3.3}
         (\chi +\ell) \int_\Omega u^2_\varepsilon v_\varepsilon &\leq \eta  \int_\Omega u_\varepsilon^\frac{7}{3}v_\varepsilon + c_4 \int_\Omega u_\varepsilon v_\varepsilon \notag \\
         &\leq \frac{1}{4} \int_\Omega  v_\varepsilon |\nabla u_\varepsilon - \chi  u_\varepsilon \nabla v_\varepsilon |^2 + \frac{c_2}{2} \int_\Omega u_\varepsilon \frac{|\nabla v_\varepsilon|^4}{v_\varepsilon^3}  + \frac{1}{4} \int_\Omega v_\varepsilon \frac{|\nabla u_\varepsilon|^2}{u_\varepsilon} +c_5 \int_\Omega u_\varepsilon v_\varepsilon,
    \end{align}
    where $c_4>0$ and $c_5>0$. Set
    \begin{align*}
        F_\varepsilon (t):= \int_\Omega u_\varepsilon \ln u_\varepsilon - \chi \int_\Omega u_\varepsilon v_\varepsilon + c_1 \int_\Omega \frac{|\nabla v_\varepsilon|^4}{v_\varepsilon^3} +c_6\qquad \text{for all }t\in (0,T_{\rm max, \varepsilon}) \quad \text{and }\varepsilon \in (0,1),
    \end{align*}
    where $c_6= \frac{|\Omega|}{e}+\chi \left \|v_0 \right \|_{L^\infty(\Omega)} \left ( \int_\Omega u_0 + \ell \int_\Omega v_0 +|\Omega| \right )$. It follows from \eqref{local-3} and \eqref{local-4} that $F_\varepsilon$ is nonnegative. Collecting \eqref{L3.1}, \eqref{L3.2}, and \eqref{L3.3}, we arrive at
    \begin{align*}
        F'_\varepsilon (t)+  &\frac{1}{4} \int_\Omega  v_\varepsilon |\nabla u_\varepsilon - \chi  u_\varepsilon \nabla v_\varepsilon |^2+ c_2\int_\Omega \frac{|\nabla v_\varepsilon|^{6}}{v_\varepsilon^{5}} + \frac{c_2}{2}\int_\Omega u_\varepsilon \frac{|\nabla v_\varepsilon|^{4}}{v_\varepsilon^{3}} \notag \\
        &\leq  (\chi+1) \int_\Omega v_\varepsilon \frac{|\nabla u_\varepsilon|^2}{u_\varepsilon} + \chi \int_\Omega u_\varepsilon \frac{|\nabla v_\varepsilon|^2}{v_\varepsilon}+(c_5+\ell ) \int_\Omega u_\varepsilon v_\varepsilon
    \end{align*}
    for all $t\in (0,T_{\rm max,\varepsilon})$ and $\varepsilon \in (0,1)$. Integrating this over time and using \eqref{local-5}, \eqref{local-5'-2}, and \eqref{local-5'-3}, we can find $c_7>0$ such that
    \begin{align*}
        F_\varepsilon(t) + &\frac{1}{4}\int_0^t \int_\Omega  v_\varepsilon |\nabla u_\varepsilon - \chi u_\varepsilon \nabla v_\varepsilon |^2+ c_2 \int_0^t \int_\Omega \frac{|\nabla v_\varepsilon|^{6}}{v_\varepsilon^{5}} + \frac{c_2}{2} \int_0^t \int_\Omega u_\varepsilon \frac{|\nabla v_\varepsilon|^{4}}{v_\varepsilon^{3}} \notag \\
        &\leq F_\varepsilon(0)+ (\chi+1) \int_0^{T_{\rm max, \varepsilon}} \int_\Omega v_\varepsilon \frac{|\nabla u_\varepsilon|^2}{u_\varepsilon} + \chi \int_0^{T_{\rm max, \varepsilon}} \int_\Omega u_\varepsilon \frac{|\nabla v_\varepsilon|^2}{v_\varepsilon}+ (c_5+\ell ) \int_0^{T_{\rm max, \varepsilon}} \int_\Omega u_\varepsilon v_\varepsilon \\
        &\leq  c_7 \qquad \text{for all }t\in (0,T_{\rm max, \varepsilon}) \quad \text{and }\varepsilon \in (0,1),
    \end{align*}
 which implies \eqref{L3-1}, \eqref{L3-2}, and \eqref{L3-3}. Moreover, from \eqref{local-3} and \eqref{local-4}, we deduce that
    \begin{align*}
        c_1 \int_\Omega \frac{|\nabla v_\varepsilon|^4}{v_\varepsilon^3} &\leq - \int_\Omega u_\varepsilon \ln u_\varepsilon + \chi \int_\Omega u_\varepsilon v_\varepsilon +c_7 \notag \\
        &\leq \frac{|\Omega|}{e} + \chi \left \| v_0 \right \|_{L^\infty(\Omega)} \left ( \int_\Omega u_0+ \ell \int_\Omega v_0 +|\Omega| \right ) +c_7
    \end{align*}
     for all $t\in (0,T_{\rm max,\varepsilon})$ and $\varepsilon \in (0,1)$, which entails \eqref{L3-1'}.
\end{proof}

Combining the uniform upper bound for the entropy functional
$F_\varepsilon$ with the dissipation estimate
\[
    \int_0^{T_{\rm max,\varepsilon}} \int_\Omega
    v_\varepsilon
    \left|\nabla u_\varepsilon
    - \chi u_\varepsilon \nabla v_\varepsilon\right|^2
    \leq C,
\]
we are now in a position to establish a space-time $L^1$
bound for $v_\varepsilon|\nabla u_\varepsilon|^2$ that is
uniform in $\varepsilon\in(0,1)$.
\begin{lemma} \label{Lp0}
    There exists $C>0$ such that
     \begin{align} \label{Lp0_1}
         \int_0 ^{T_{\rm max, \varepsilon}} \int_\Omega v_{\varepsilon}|\nabla u_{\varepsilon} |^2 \leq C \qquad \text{for all } \varepsilon \in (0,1).
    \end{align}
\end{lemma}
\begin{proof}
     By \eqref{LMGPT-1} in Lemma~\ref{LMGPT}, we can find $c_1>0$ such that
    \begin{align*}
        \int_\Omega u_\varepsilon^\frac{7}{3}v_\varepsilon \leq c_1 \int_\Omega v_\varepsilon |\nabla u_\varepsilon - \chi  u_\varepsilon \nabla v_\varepsilon |^2 +c_1 \int_\Omega u_\varepsilon \frac{|\nabla v_\varepsilon|^4}{v_\varepsilon^3} +c_1\int_\Omega v_\varepsilon \frac{|\nabla u_\varepsilon|^2}{u_\varepsilon}+c_1 \int_\Omega u_\varepsilon v_\varepsilon.
    \end{align*}
    Integrating this over time and applying \eqref{L3-1}, \eqref{L3-2}, \eqref{local-5'-2}, and \eqref{local-5}, we obtain
    \begin{align} \label{Lp0.1}
        \int_0^{T_{\rm max, \varepsilon}}  \int_\Omega u_\varepsilon^\frac{7}{3}v_\varepsilon \leq c_2 \qquad \text{for all } \varepsilon \in (0,1),
    \end{align}
    where $c_2>0$. We now prove that there exists $c_3>0$ such that
    \begin{align} \label{Lp0.2}
         \int_0^{T_{\rm max, \varepsilon}}  \int_\Omega  v_\varepsilon u_\varepsilon^2 |\nabla v_\varepsilon|^2 \leq c_3  \qquad \text{for all } \varepsilon \in (0,1).
    \end{align}
    Applying H\"older's inequality and using the estimates \eqref{L3-1'} and \eqref{local-3}, we infer that
    \begin{align} \label{Lp0.3}
        \int_\Omega  v_\varepsilon u_\varepsilon^2 |\nabla v_\varepsilon|^2 &\leq \left \{ \int_\Omega \frac{|\nabla v_\varepsilon
        |^4}{v_\varepsilon^3 } \right \}^\frac{1}{2} \cdot \left \{ \int_\Omega u_\varepsilon \right \}^\frac{1}{6} \cdot \left \{ \int_\Omega u_\varepsilon^{\frac{11}{2}} v_\varepsilon^{\frac{15}{2}}  \right \}^\frac{1}{3}  \notag \\
        &\leq c_4 \left \| u_\varepsilon^{\frac{11}{6}}v_\varepsilon ^\frac{5}{2} \right \|_{L^3(\Omega)},
    \end{align}
    for some $c_4>0$. Making use of Lemma \ref{PL1} and \eqref{local-4}, we can find a positive constant $c_5$ such that
    \begin{align} \label{Lp0.4}
        c_4 \left \| u_\varepsilon^{\frac{11}{6}}v_\varepsilon ^\frac{5}{2} \right \|_{L^3(\Omega)} \leq c_5 \int_\Omega u_\varepsilon^{-\frac{1}{6}} v_\varepsilon |\nabla u_\varepsilon|^2+c_5 \int_\Omega u_\varepsilon^\frac{11}{6} v_\varepsilon^\frac{1}{2} |\nabla v_\varepsilon|^2 +c_5 \int_\Omega u_\varepsilon v_\varepsilon.
    \end{align}
    Applying Young's inequality with $\eta = \min \left \{ \frac{1}{4},\frac{1}{4\chi^2} \right \}$ and then the Cauchy--Schwarz inequality, we obtain
    \begin{align} \label{Lp0.5}
         c_5 \int_\Omega u_\varepsilon^{-\frac{1}{6}} v_\varepsilon |\nabla u_\varepsilon|^2 &\leq \eta  \int_\Omega v_\varepsilon |\nabla u_\varepsilon|^2 +c_6 \int_\Omega v_\varepsilon \frac{|\nabla u_\varepsilon|^2}{u_\varepsilon} \notag \\
         &\leq \frac{1}{2}\int_\Omega v_\varepsilon |\nabla u_\varepsilon - \chi  u_\varepsilon \nabla v_\varepsilon |^2 + \frac{1}{2} \int_\Omega v_\varepsilon u_\varepsilon^2 |\nabla v_\varepsilon|^2 +c_6 \int_\Omega v_\varepsilon \frac{|\nabla u_\varepsilon|^2}{u_\varepsilon},
    \end{align}
    where $c_6>0$. One more application of Young's inequality yields the existence of $c_7>0$ such that
    \begin{align}  \label{Lp0.6}
        c_5 \int_\Omega u_\varepsilon^\frac{11}{6} v_\varepsilon^\frac{1}{2} |\nabla v_\varepsilon|^2 &= c_5 \int_\Omega \left ( u_\varepsilon^2 v_\varepsilon |\nabla v_\varepsilon|^2  \right )^\frac{3}{4} \cdot \left ( u_\varepsilon^\frac{4}{3} \frac{|\nabla v_\varepsilon |^2}{v_\varepsilon} \right )^\frac{1}{4} \notag \\
        &\leq \frac{1}{4}\int_\Omega v_\varepsilon u_\varepsilon^2 |\nabla v_\varepsilon|^2 + c_7 \int_\Omega u_\varepsilon^\frac{4}{3} \frac{|\nabla v_\varepsilon |^2}{v_\varepsilon} \notag \\
        &\leq \frac{1}{4}\int_\Omega v_\varepsilon u_\varepsilon^2 |\nabla v_\varepsilon|^2 + c_7 \int_\Omega u_\varepsilon \frac{|\nabla v_\varepsilon|^4}{v_\varepsilon^3} +c_7 \int_\Omega u_\varepsilon^\frac{5}{3}v_\varepsilon \notag \\
        &\leq \frac{1}{4}\int_\Omega v_\varepsilon u_\varepsilon^2 |\nabla v_\varepsilon|^2 + c_7 \int_\Omega u_\varepsilon \frac{|\nabla v_\varepsilon|^4}{v_\varepsilon^3} +c_7 \int_\Omega u_\varepsilon^\frac{7}{3}v_\varepsilon+ c_7 \int_\Omega u_\varepsilon v_\varepsilon.
    \end{align}
    Collecting the estimates from \eqref{Lp0.3} to \eqref{Lp0.6}, we obtain
    \begin{align*}
        \frac{1}{4}   \int_\Omega  v_\varepsilon u_\varepsilon^2 |\nabla v_\varepsilon|^2 &\leq \frac{1}{2}\int_\Omega v_\varepsilon |\nabla u_\varepsilon - \chi u_\varepsilon \nabla v_\varepsilon |^2 + c_6 \int_\Omega v_\varepsilon \frac{|\nabla u_\varepsilon|^2}{u_\varepsilon} \\
        &\quad+ c_7 \int_\Omega u_\varepsilon \frac{|\nabla v_\varepsilon|^4}{v_\varepsilon^3} +c_7 \int_\Omega u_\varepsilon^\frac{7}{3}v_\varepsilon+ (c_5+c_7)\int_\Omega u_\varepsilon v_\varepsilon.
    \end{align*}
     Integrating this over $(0,T_{\rm max, \varepsilon})$ and using \eqref{L3-1}, \eqref{L3-2}, \eqref{local-5'-2}, \eqref{local-5}, and \eqref{Lp0.1}, we deduce \eqref{Lp0.2}. Finally, by applying the Cauchy--Schwarz inequality and using \eqref{L3-2} and \eqref{Lp0.2}, we can find $c_8>0$ such that
     \begin{align*}
         \int_0^{T_{\rm max, \varepsilon}} \int_\Omega v_\varepsilon |\nabla u_\varepsilon|^2 &\leq 2    \int_0^{T_{\rm max, \varepsilon}} \int_\Omega v_\varepsilon |\nabla u_\varepsilon - \chi  u_\varepsilon \nabla v_\varepsilon |^2 +  2 \chi^2   \int_0^{T_{\rm max, \varepsilon}} \int_\Omega v_\varepsilon u_\varepsilon^2|\nabla v_\varepsilon|^2   \\
         &\leq c_8 \qquad \text{for all }\varepsilon \in (0,1),
     \end{align*}
     which finishes the proof.
\end{proof}

\section{\texorpdfstring{$L^p$ boundedness of $u_\varepsilon$}{Lp boundedness of u\_epsilon}} \label{S5}
In this section, we employ a bootstrap argument to establish
uniform $L^p(\Omega)$ bounds on $u_\varepsilon$ for arbitrary $p>1$. The key
observation is that a uniform $L^p(\Omega)$ bound for
$u_\varepsilon$, together with the corresponding weighted
gradient estimate, can be improved to yield analogous
estimates with $p$ replaced by $\frac{7p}{6}$. This
bootstrap step is made precise in the following lemma.
  \begin{lemma}
\label{iteration}
Let $\Omega\subset\mathbb{R}^3$ be a bounded convex domain with smooth boundary, and let $\chi>0$, $\ell \geq 0$, and $p_0 \geq 1$. Suppose that there exists $M>0$ such that
\begin{align}
    \int_\Omega u_\varepsilon^{p_0}(\cdot,t)\le M
    \qquad \text{for all } t\in(0,T_{\max,\varepsilon})
    \text{ and } \varepsilon\in(0,1),
    \label{M-1}
\end{align}
and
\begin{align}
    \int_0^{T_{\max,\varepsilon}}\int_\Omega
    u_\varepsilon^{p_0-1}v_\varepsilon|\nabla u_\varepsilon|^2\le M
    \qquad \text{for all } \varepsilon\in(0,1).
    \label{M-2}
\end{align}
Then, for every $1< p \le\frac{7p_0}{6}$, there exists
$C=C(M,p)>0$ such that
\begin{align}
    \int_\Omega u_\varepsilon^p(\cdot,t)\le C
    \qquad \text{for all } t\in(0,T_{\max,\varepsilon})
    \text{ and } \varepsilon\in(0,1),
    \label{M-3}
\end{align}
and
\begin{align}
    \int_0^{T_{\max,\varepsilon}}\int_\Omega
    u_\varepsilon^{p-1}v_\varepsilon|\nabla u_\varepsilon|^2
    \le C
    \qquad \text{for all } \varepsilon\in(0,1).
    \label{M-4}
\end{align}
\end{lemma}
\begin{proof}
    First, we shall prove \eqref{M-3} and \eqref{M-4} in the case $p= \frac{7p_0}{6}$. By multiplying the first equation of \eqref{2} by $u_\varepsilon^{p-1}$ and applying Young's inequality, we obtain
    \begin{align} \label{iteration.1}
        \frac{1}{p} \frac{d}{dt} \int_\Omega u_\varepsilon^p &= -(p-1)\int_\Omega u_\varepsilon^{p-1}v_\varepsilon |\nabla u_\varepsilon|^2 + \chi (p-1) \int_\Omega u_\varepsilon^p v_\varepsilon \nabla u_\varepsilon \cdot \nabla v_\varepsilon +\ell \int_\Omega u_\varepsilon^p v_\varepsilon \notag \\
        &\leq - \frac{p-1}{2}\int_\Omega u_\varepsilon^{p-1}v_\varepsilon |\nabla u_\varepsilon|^2 + \frac{\chi^2(p-1)}{2} \int_\Omega u^{p+1} v_\varepsilon |\nabla v_\varepsilon|^2 +\ell \int_\Omega u_\varepsilon^p v_\varepsilon
    \end{align}
    for all $t \in (0,T_{\rm max, \varepsilon})$ and $\varepsilon \in (0,1)$. Applying H\"older's inequality and using \eqref{M-1} and \eqref{L3-1'}, we can find $c_1>0$ such that
    \begin{align} \label{iteration.2}
       \frac{\chi^2(p-1)}{2}  \int_\Omega u^{p+1} v_\varepsilon |\nabla v_\varepsilon|^2&= \frac{\chi^2(p-1)}{2}  \int_\Omega u^{\frac{7p_0}{6}+1} v_\varepsilon |\nabla v_\varepsilon|^2 \notag \\
        &\leq \frac{\chi^2(p-1)}{2}  \left \{ \int_\Omega \frac{|\nabla v_\varepsilon|^4}{v_\varepsilon^3} \right \}^\frac{1}{2} \cdot  \left \{ \int_\Omega u_\varepsilon^{p_0} \right \}^\frac{1}{6} \cdot \left \{ \int_\Omega u_\varepsilon^{3p_0+3} v_\varepsilon^\frac{15}{2} \right \}^\frac{1}{3} \notag \\
        &\leq c_1 \left \| u_\varepsilon^{p_0+1}v_\varepsilon^\frac{5}{2} \right \|_{L^3(\Omega)}.
    \end{align}
    In view of Lemma \ref{PL1}, \eqref{local-3}, and \eqref{local-4}, we can find $c_2>0$ and $c_3>0$ such that
    \begin{align} \label{iteration.3}
        c_1 \left \| u_\varepsilon^{p_0+1}v_\varepsilon^\frac{5}{2} \right \|_{L^3(\Omega)}
        &\leq c_2  \int_\Omega u_\varepsilon^{p_0-1}v_\varepsilon^\frac{5}{2} |\nabla u_\varepsilon|^2+c_3 \int_\Omega u_\varepsilon^{p_0+1} v_\varepsilon^\frac{1}{2} |\nabla v_\varepsilon|^2 +c_3 \left \{ \int_\Omega u_\varepsilon \right \}^{p_0} \cdot \int_\Omega u_\varepsilon v_\varepsilon  \notag \\
        &\leq c_3 \int_\Omega u_\varepsilon^{p_0-1}v_\varepsilon |\nabla u_\varepsilon|^2+c_3 \int_\Omega u_\varepsilon^{p_0+1} v_\varepsilon^\frac{1}{2} |\nabla v_\varepsilon|^2 +c_3 \int_\Omega u_\varepsilon v_\varepsilon.
    \end{align}
    Several applications of Young's inequality give
    \begin{align} \label{iteration.4}
        c_3 \int_\Omega u_\varepsilon^{p_0+1} v_\varepsilon^\frac{1}{2} |\nabla v_\varepsilon|^2 &= c_3 \int_\Omega \left ( u_\varepsilon^{\frac{7p_0}{6}+1} v_\varepsilon |\nabla v_\varepsilon|^2 \right )^\frac{3}{4} \cdot \left ( u_\varepsilon^{1+ \frac{p_0}{2}} \frac{|\nabla v_\varepsilon|^2}{v_\varepsilon}  \right )^\frac{1}{4} \notag \\
        &\leq  \frac{\chi^2(p-1)}{4}  \int_\Omega u_\varepsilon^{\frac{7p_0}{6}+1} v_\varepsilon |\nabla v_\varepsilon|^2+ c_4 \int_\Omega u_\varepsilon^{1+\frac{p_0}{2}} \frac{|\nabla v_\varepsilon|^2}{v_\varepsilon} \notag \\
        &\leq  \frac{\chi^2(p-1)}{4}  \int_\Omega u^{\frac{7p_0}{6}+1} v_\varepsilon |\nabla v_\varepsilon|^2+ c_4 \int_\Omega u_\varepsilon  \frac{|\nabla v_\varepsilon|^4}{v_\varepsilon^3} + c_4\int_\Omega u_\varepsilon^{p_0+1}v_\varepsilon,
    \end{align}
    where $c_4>0$. Using Young's inequality and Lemma \ref{LM}, we can find $c_5>0$ and $c_6>0$ such that
    \begin{align} \label{iteration.5}
        c_4\int_\Omega u_\varepsilon^{p_0+1}v_\varepsilon+ \ell \int_\Omega u_\varepsilon^{\frac{7p_0}{6}}v_\varepsilon &\leq \int_\Omega u_\varepsilon^{1+\frac{4p_0}{3}} v_\varepsilon +c_5 \int_\Omega u_\varepsilon v_\varepsilon \notag \\
        &\leq c_6 \int_\Omega u_\varepsilon^{\frac{2p_0}{3}-1} v_\varepsilon |\nabla u_\varepsilon|^2+  c_6 \int_\Omega u_\varepsilon \frac{|\nabla v_\varepsilon|^4}{v_\varepsilon^3} +c_6 \int_\Omega u_\varepsilon v_\varepsilon \notag \\
        &\leq c_6 \int_\Omega u_\varepsilon^{p_0-1} v_\varepsilon |\nabla u_\varepsilon|^2+c_6 \int_\Omega u_\varepsilon^{-1} v_\varepsilon |\nabla u_\varepsilon|^2 \notag \\
        &\quad+  c_6 \int_\Omega u_\varepsilon \frac{|\nabla v_\varepsilon|^4}{v_\varepsilon^3} +c_6 \int_\Omega u_\varepsilon v_\varepsilon.
    \end{align}
    Collecting the estimates from \eqref{iteration.2} to \eqref{iteration.5}, we obtain
    \begin{align}\label{iteration.6}
      \frac{\chi^2(p-1)}{4} \int_\Omega u^{p+1} v_\varepsilon |\nabla v_\varepsilon|^2 +\ell \int_\Omega u_\varepsilon^p v_\varepsilon &=    \frac{\chi^2(p-1)}{4}  \int_\Omega u^{\frac{7p_0}{6}+1} v_\varepsilon |\nabla v_\varepsilon|^2 + \ell \int_\Omega u_\varepsilon^{\frac{7p_0}{6}}v_\varepsilon \notag \\
      &\leq (c_3+c_6)\int_\Omega u_\varepsilon^{p_0-1} v_\varepsilon |\nabla u_\varepsilon|^2+(c_4+c_6)\int_\Omega u_\varepsilon \frac{|\nabla v_\varepsilon|^4}{v_\varepsilon^3}  \notag \\
      &\quad+c_6 \int_\Omega u_\varepsilon^{-1} v_\varepsilon |\nabla u_\varepsilon|^2 +c_6 \int_\Omega u_\varepsilon v_\varepsilon.
    \end{align}
    Combining \eqref{iteration.1} and \eqref{iteration.6}, we can find $c_7>0$ such that
    \begin{align*}
          \frac{1}{p} \frac{d}{dt} \int_\Omega u_\varepsilon^p +\frac{p-1}{2}\int_\Omega u_\varepsilon^{p-1}v_\varepsilon |\nabla u_\varepsilon|^2 &\leq c_7\int_\Omega u_\varepsilon^{p_0-1} v_\varepsilon |\nabla u_\varepsilon|^2+c_7\int_\Omega u_\varepsilon \frac{|\nabla v_\varepsilon|^4}{v_\varepsilon^3}  \notag \\
      &\quad+c_7 \int_\Omega u_\varepsilon^{-1} v_\varepsilon |\nabla u_\varepsilon|^2 +c_7 \int_\Omega u_\varepsilon v_\varepsilon
    \end{align*}
    for all $t \in (0,T_{\rm max, \varepsilon})$ and $\varepsilon \in (0,1)$. Integrating this over time and using \eqref{M-1}, \eqref{L3-1}, \eqref{local-5'-2}, and \eqref{local-5}, we infer that
    \begin{align*}
        \frac{1}{p} \int_\Omega u^p_\varepsilon(\cdot,t) + \frac{p-1}{2}\int_0^t \int_\Omega  u_\varepsilon^{p-1}v_\varepsilon |\nabla u_\varepsilon|^2  &\leq \frac{1}{p}\int_\Omega (u_0+1)^p+  c_7 \int_0^{T_{\rm max,\varepsilon}} \int_\Omega u_\varepsilon^{p_0-1} v_\varepsilon |\nabla u_\varepsilon|^2 \notag \\
        &\quad+c_7 \int_0^{T_{\rm max,\varepsilon}}\int_\Omega u_\varepsilon \frac{|\nabla v_\varepsilon|^4}{v_\varepsilon^3} +c_7 \int_0^{T_{\rm max,\varepsilon}} \int_\Omega u_\varepsilon^{-1} v_\varepsilon |\nabla u_\varepsilon|^2 \notag \\
        &\quad+c_7 \int_0^{T_{\rm max,\varepsilon}} \int_\Omega u_\varepsilon v_\varepsilon \\
      &\leq c_8 \qquad \text{for all }t\in (0,T_{\rm max, \varepsilon}) \quad \text{and }\varepsilon \in (0,1),
    \end{align*}
    where $c_8>0$. This implies \eqref{M-3} and \eqref{M-4} for $p=\frac{7p_0}{6}$. For $1<p<\frac{7p_0}{6}$, we apply Young's inequality together with \eqref{M-3} and \eqref{M-4} for $p=\frac{7p_0}{6}$ and use \eqref{Lp0_1} to deduce that
    \begin{align*}
        \int_\Omega u_\varepsilon^p(\cdot,t) &\leq  \int_\Omega u_\varepsilon^{\frac{7p_0}{6}}(\cdot,t)+|\Omega| \\
            &\leq c_{10} \qquad \text{for all }t\in (0,T_{\rm max,\varepsilon}) \quad \text{and }\varepsilon \in (0,1),
    \end{align*}
    and
    \begin{align*}
        \int_0^{T_{\rm max, \varepsilon}} \int_\Omega u_\varepsilon^{p-1} v_\varepsilon |\nabla u_\varepsilon|^2 &\leq   \int_0^{T_{\rm max, \varepsilon}} \int_\Omega u_\varepsilon^{\frac{7p_0}{6}-1} v_\varepsilon |\nabla u_\varepsilon|^2  + \int_0^{T_{\rm max, \varepsilon}} \int_\Omega v_\varepsilon |\nabla u_\varepsilon|^2 \notag \\
        &\leq c_{11} \qquad \text{for all }\varepsilon \in (0,1),
    \end{align*}
    where $c_{10}>0$ and $c_{11}>0$. Therefore, \eqref{M-3} and \eqref{M-4} also hold for any $1<p< \frac{7p_0}{6}$, which completes the proof.
\end{proof}
In the following lemma, we establish the $L^p$ boundedness of $u_\varepsilon$ for every $p>1$.
\begin{lemma} \label{Lp}
    Let $\Omega\subset\mathbb{R}^3$ be a bounded convex domain with smooth boundary, and let $\chi>0$ and $\ell \geq 0$. For any $p>1$, there exists $C_1=C_1(p)>0$ such that
    \begin{align} \label{Lp-1}
        \int_\Omega u_\varepsilon^p(\cdot,t) \leq C_1 \qquad \text{for all }t\in (0,T_{\rm max, \varepsilon}) \quad \text{and } \varepsilon \in (0,1).
    \end{align}
    Moreover, there exists $C_2>0$ such that
    \begin{align} \label{Lp-2}
        \int_0^{T_{\rm max, \varepsilon}}  \int_\Omega \frac{|\nabla v_\varepsilon|^{8}}{v_\varepsilon^7} \leq C_2  \qquad \text{for all }\varepsilon \in (0,1).
    \end{align}
\end{lemma}
\begin{proof}
    Set $p_k= \left ( \frac{7}{6} \right )^k$ for $k \in \mathbb{N}$. From \eqref{local-3} and Lemma \ref{Lp0}, we can find $C>0$ such that
    \begin{align*}
        \int_\Omega u^{p_0}(\cdot,t) \leq C \qquad \text{for all }t\in (0,T_{\rm max, \varepsilon}) \quad \text{and } \varepsilon \in (0,1)
    \end{align*}
    and
    \begin{align*}
         \int_0^{T_{\rm max, \varepsilon}}  \int_\Omega u_\varepsilon^{p_0-1} v_\varepsilon |\nabla u_\varepsilon|^2 \leq C \qquad \text{for all } \varepsilon \in (0,1).
    \end{align*}
    Hence, by an inductive argument and Lemma \ref{iteration}, we deduce that for any $k \geq 1$, there exists $C_k>0$ such that
      \begin{align*}
        \int_\Omega u_\varepsilon^{p_k}(\cdot,t) \leq C_k \qquad \text{for all }t\in (0,T_{\rm max, \varepsilon}) \quad \text{and } \varepsilon \in (0,1)
    \end{align*}
    and
    \begin{align*}
         \int_0^{T_{\rm max, \varepsilon}}  \int_\Omega u_\varepsilon^{p_k-1} v_\varepsilon |\nabla u_\varepsilon|^2 \leq C_k \qquad \text{for all } \varepsilon \in (0,1).
    \end{align*}
    For any $p>1$, there exists $k_0\geq 1$ such that $p_{k_0}>p$ because $p_k \to \infty$. By Young's inequality, we can find $c_1>0$ such that
    \begin{align*}
        \int_\Omega u_\varepsilon^{p}(\cdot,t) &\leq \int_\Omega u_\varepsilon^{p_{k_0}}(\cdot,t) +|\Omega|\notag \\
        &\leq c_1 \qquad \text{for all }t\in (0,T_{\rm max, \varepsilon}) \quad \text{and } \varepsilon \in (0,1),
    \end{align*}
    which implies \eqref{Lp-1}. Moreover, using \eqref{Lp0_1}, we can find $c_2>0$ such that
    \begin{align} \label{Lp.1}
         \int_0^{T_{\rm max, \varepsilon}}  \int_\Omega u_\varepsilon^{p-1} v_\varepsilon |\nabla u_\varepsilon|^2 &\leq  \int_0^{T_{\rm max, \varepsilon}}  \int_\Omega v_\varepsilon |\nabla u_\varepsilon|^2+  \int_0^{T_{\rm max, \varepsilon}}  \int_\Omega u_\varepsilon^{p_{k_0}-1} v_\varepsilon |\nabla u_\varepsilon|^2 \notag \\
         &\leq c_2 \qquad \text{for all } \varepsilon \in (0,1).
    \end{align}
    We now apply \eqref{Lp-1} with $p= \frac{9}{4}$ and \eqref{Lp.1} with $p=\frac{3}{2}$. Using these bounds together with Lemma \ref{LM} and the estimates \eqref{L3-1} and \eqref{local-5}, we can find $c_3>0$ and $c_4>0$ such that
    \begin{align}\label{Lp.2}
\int_0^{T_{\rm max, \varepsilon}}  \int_\Omega u_\varepsilon^{4} v_\varepsilon &\leq c_3 \int_0^{T_{\rm max, \varepsilon}}  \int_\Omega u_\varepsilon^\frac{1}{2} v_\varepsilon |\nabla u_\varepsilon|^2 +c_3 \int_0^{T_{\rm max, \varepsilon}}  \int_\Omega  u_\varepsilon \frac{|\nabla v_\varepsilon|^4}{v_\varepsilon^3} +c_3 \int_0^{T_{\rm max, \varepsilon}}  \int_\Omega  u_\varepsilon v_\varepsilon  \notag \\
&\leq c_4 \qquad \text{for all } \varepsilon \in (0,1).
    \end{align}
    Next, we apply the estimate \eqref{W-1} of Lemma~\ref{W} to infer that
    \begin{align*}
        \frac{d}{dt} \int_\Omega \frac{|\nabla v_\varepsilon|^6}{v_\varepsilon^5} + c_5 \int_\Omega \frac{|\nabla v_\varepsilon|^8}{v_\varepsilon^7} \leq c_6 \int_\Omega u_\varepsilon^4 v_\varepsilon \qquad \text{for all }t\in (0,T_{\rm max, \varepsilon}) \quad \text{and } \varepsilon \in (0,1),
    \end{align*}
    where $c_5>0$ and $c_6>0$. Integrating this inequality over time and using \eqref{Lp.2}, we immediately obtain
    \begin{align*}
        c_5 \int_0^{T_{\rm max, \varepsilon}} \int_\Omega \frac{|\nabla v_\varepsilon|^8}{v_\varepsilon^7} &\leq  \int_\Omega \frac{|\nabla v_0|^6}{v_0^5} + c_6 \int_0^{T_{\rm max, \varepsilon}}  \int_\Omega u_\varepsilon^{4} v_\varepsilon \\
        &\leq  \int_\Omega \frac{|\nabla v_0|^6}{v_0^5} + c_4c_6\qquad \text{for all } \varepsilon \in (0,1),
    \end{align*}
    which entails \eqref{Lp-2} and completes the proof.
\end{proof}

\section{\texorpdfstring{$L^\infty$ boundedness of $u_\varepsilon$ and proofs of the main results}{L-infinity boundedness of u\_epsilon and proofs of the main results}} \label{S6}

The purpose of this section is to derive an $L^\infty$ estimate
for $u_\varepsilon$ and then apply it to establish the global
existence of weak solutions to the system \eqref{1}. To prove
the following results, we adapt standard arguments from
\cite{Le2026JDE,Winkler-2024} to the system \eqref{2}. Nevertheless, for the convenience of the reader, we provide
detailed proofs here. Let us begin with the following lemma,
which provides an $L^\infty$ estimate for $\nabla v_\varepsilon$.
\begin{lemma} \label{Unif-v}
  Let $\Omega \subset \mathbb{R}^3$ be a bounded convex domain with smooth boundary, and let $\chi>0$ and $\ell \geq 0$. Then there exists $C>0$ such that
 \begin{align*}
     \left \| \nabla v_\varepsilon(\cdot,t) \right \|_{L^\infty(\Omega)} \leq C \qquad \text{for all }t \in (0,T_{\rm max, \varepsilon}) \quad \text{and } \varepsilon \in (0,1).
 \end{align*}
\end{lemma}

\begin{proof}
    Applying Lemma~\ref{Lp}, we can find $c_1>0$ such that
\begin{equation*}
    \|u_\varepsilon(\cdot,t)\|_{L^6(\Omega)} \leq c_1
    \qquad \text{for all } t\in(0,T_{\mathrm{max},\varepsilon})
    \quad \text{and } \varepsilon\in(0,1).
\end{equation*}
Using the variation-of-constants formula and the standard
smoothing estimates for the Neumann heat semigroup
(see \cite[Lemma~1.3]{Winkler-2010}), we can find positive constants
$c_2$ and $c_3$ such that
\begin{align*}
    &\|\nabla v_\varepsilon(\cdot,t)\|_{L^\infty(\Omega)}\\
    &\quad \leq
    \|\nabla e^{t(\Delta-1)}v_0\|_{L^\infty(\Omega)}
    +\int_0^t
    \left\|\nabla e^{(t-s)(\Delta-1)}
    \left[(1-u_\varepsilon(\cdot,s))v_\varepsilon(\cdot,s)\right]
    \right\|_{L^\infty(\Omega)}\,ds\\
    &\quad \leq c_2\|v_0\|_{W^{1,\infty}(\Omega)}
    +c_2\int_0^t
    \left(1+(t-s)^{-\frac34}\right)e^{-(t-s)}
    \|(1-u_\varepsilon(\cdot,s))v_\varepsilon(\cdot,s)\|_{L^6(\Omega)}
    \,ds\\
    &\quad \leq c_2\|v_0\|_{W^{1,\infty}(\Omega)}
    +c_2\|v_0\|_{L^\infty(\Omega)}
    \left(c_1+|\Omega|^{\frac16}\right)
    \int_0^\infty
    \left(1+\sigma^{-\frac34}\right)e^{-\sigma}\,d\sigma\\
    &\quad \leq c_3
\end{align*}
for all $t\in(0,T_{\mathrm{max},\varepsilon})$ and
$\varepsilon\in(0,1)$, where we have used the fact that
$\|v_\varepsilon(\cdot,t)\|_{L^\infty(\Omega)}
\leq \|v_0\|_{L^\infty(\Omega)}$ and that
$\int_0^\infty(1+\sigma^{-\frac34})e^{-\sigma}\,d\sigma<\infty$.
This completes the proof.
\end{proof}

The $L^p$ bounds on $u_\varepsilon$ for arbitrary $p>1$ and the key inequality established in Lemma~\ref{Moser} allow us to adapt the two-dimensional Moser iteration in \cite{Winkler-2024} to three dimensions. In the following lemma, we use this argument to prove the uniform boundedness of $u_\varepsilon$.

\begin{lemma}\label{Linf}
    Let $\Omega\subset\mathbb{R}^3$ be a bounded convex domain
    with smooth boundary, and let $\chi>0$ and $\ell\geq 0$.
    Then there exists a positive constant $C$, independent of $\varepsilon$,
    such that
    \begin{equation}\label{Linf-1}
        \|u_\varepsilon(\cdot,t)\|_{L^\infty(\Omega)}
        \leq C
        \qquad \text{for all } t\in(0,T_{\mathrm{max},\varepsilon})
        \quad\text{and }\varepsilon\in(0,1).
    \end{equation}
\end{lemma}

\begin{proof}
   By applying Lemma~\ref{Unif-v}, we can find
    $c_1>0$ such that
    \begin{equation}\label{Linf.1}
        \|\nabla v_\varepsilon(\cdot,t)\|_{L^\infty(\Omega)}
        \leq c_1
        \qquad \text{for all }t\in(0,T_{\mathrm{max},\varepsilon})
        \quad\text{and }\varepsilon\in(0,1).
    \end{equation}
    For each $k\in\mathbb{N}$, we set
    \[
        p_k:=3\cdot 2^k
    \]
    and, given $\varepsilon\in(0,1)$ and
    $T\in(0,T_{\mathrm{max},\varepsilon})$, define
    \begin{equation}\label{Linf.2}
        M_{k,\varepsilon}(T)
        :=1+\sup_{t\in(0,T)}
        \int_\Omega u_\varepsilon^{p_k}(\cdot,t).
    \end{equation}
    The local regularity of $u_\varepsilon$ guarantees that
    $M_{k,\varepsilon}(T)<\infty$ for every $k\in\mathbb{N}$.
    Furthermore, since $p_0=3$, an application of \eqref{Lp-1}
    in Lemma~\ref{Lp} yields $c_2>1$ such that
    \begin{equation}\label{Linf.3}
        M_{0,\varepsilon}(T)\leq c_2
        \qquad \text{for all }T\in(0,T_{\mathrm{max},\varepsilon})
        \quad\text{and }\varepsilon\in(0,1).
    \end{equation}
     Multiplying the first equation in \eqref{2}
    by $p_k u_\varepsilon^{p_k-1}$ and integrating by parts,
    we obtain from Young's inequality and \eqref{Linf.1} that
    \begin{align}\label{Linf.4}
        \frac{d}{dt}\int_\Omega u_\varepsilon^{p_k}
        &\leq
        -\frac{p_k(p_k-1)}{2}
        \int_\Omega u_\varepsilon^{p_k-1}v_\varepsilon
        |\nabla u_\varepsilon|^2
        \notag\\
        &\quad
        +\frac{p_k(p_k-1)\chi^2}{2}
        \int_\Omega u_\varepsilon^{p_k+1}
        v_\varepsilon|\nabla v_\varepsilon|^2
        +p_k\ell\int_\Omega u_\varepsilon^{p_k}v_\varepsilon
        \notag\\
        &\leq
        -\frac{p_k^2}{4}
        \int_\Omega u_\varepsilon^{p_k-1}v_\varepsilon
        |\nabla u_\varepsilon|^2
        +\frac{c_1^2\chi^2p_k^2}{2}
        \int_\Omega u_\varepsilon^{p_k+1}v_\varepsilon
        \notag\\
        &\quad
        +p_k\ell\int_\Omega u_\varepsilon^{p_k}v_\varepsilon
        \notag\\
        &\leq
        -\frac{p_k^2}{4}
        \int_\Omega u_\varepsilon^{p_k-1}v_\varepsilon
        |\nabla u_\varepsilon|^2
        +c_3p_k^2\int_\Omega u_\varepsilon^{p_k+1}v_\varepsilon
        \notag\\
        &\quad
        +c_3p_k^2\int_\Omega u_\varepsilon v_\varepsilon \qquad \text{for all }t\in (0,T_{\rm max, \varepsilon}) \quad \text{and }\varepsilon \in (0,1),
    \end{align}
    where
    \(
        c_3:=\frac{c_1^2\chi^2}{2}+\ell+1.
    \)
        Since $p_k\geq 6$ for all $k\geq 1$, we may apply
    Lemma~\ref{Moser} with $p_*=6$, $p=p_k$, and
    $\eta=\frac{1}{4c_3}$ to obtain
    \begin{align}\label{Linf.5}
        \int_\Omega u_\varepsilon^{p_k+1}v_\varepsilon
        &\leq
        \frac{1}{4c_3}
        \int_\Omega u_\varepsilon^{p_k-1}v_\varepsilon
        |\nabla u_\varepsilon|^2
        \notag\\
        &\quad
        +\frac{1}{4c_3}
        \left(\int_\Omega u_\varepsilon^{\frac{p_k}{2}}\right)
        ^{\frac{2(p_k+1)}{p_k}}
        \int_\Omega\frac{|\nabla v_\varepsilon|^8}
        {v_\varepsilon^7}
        \notag\\
        &\quad
        +K(4c_3)^\kappa p_k^{2\kappa}
        \left(\int_\Omega u_\varepsilon^{\frac{p_k}{2}}\right)^2
        \int_\Omega u_\varepsilon v_\varepsilon
    \end{align}
    for some constants $K>0$ and $\kappa>0$ independent of
    $k$, $T$, and $\varepsilon$. Substituting \eqref{Linf.5} into \eqref{Linf.4} and observing
    that $p_k/2=p_{k-1}$, we infer from \eqref{Linf.2} that
    \begin{align}\label{Linf.6}
        \frac{d}{dt}\int_\Omega u_\varepsilon^{p_k}
        &\leq
        \frac{p_k^2}{4}
        M_{k-1,\varepsilon}^{\frac{2(p_k+1)}{p_k}}(T)
        \int_\Omega\frac{|\nabla v_\varepsilon|^8}
        {v_\varepsilon^7}
        \notag\\
        &\quad
        +K4^\kappa c_3^{\kappa+1}p_k^{2\kappa+2}
        M_{k-1,\varepsilon}^2(T)
        \int_\Omega u_\varepsilon v_\varepsilon
        \notag\\
        &\quad
        +c_3p_k^2\int_\Omega u_\varepsilon v_\varepsilon
        \notag\\
        &\leq
        c_4p_k^{2\kappa+2}
        M_{k-1,\varepsilon}^{\frac{2(p_k+1)}{p_k}}(T)
        \left\{
        \int_\Omega\frac{|\nabla v_\varepsilon|^8}
        {v_\varepsilon^7}
        +\int_\Omega u_\varepsilon v_\varepsilon
        \right\}
    \end{align}
    for all $t\in(0,T)$, where
    \[
        c_4:=1+c_3+K4^\kappa c_3^{\kappa+1}.
    \]
 Combining \eqref{Lp-2}
    and \eqref{local-5}, we obtain a constant $c_5>1$ such that
    \begin{equation*}
        \int_0^{T_{\mathrm{max},\varepsilon}}
        \int_\Omega\frac{|\nabla v_\varepsilon|^8}
        {v_\varepsilon^7}
        +\int_0^{T_{\mathrm{max},\varepsilon}}
        \int_\Omega u_\varepsilon v_\varepsilon
        \leq c_5
        \qquad\text{for all }\varepsilon\in(0,1).
    \end{equation*}
    Consequently, integrating \eqref{Linf.6} over $(0,t)$
    and recalling that $u_\varepsilon(\cdot,0)=u_0+\varepsilon$,
    we arrive at
    \begin{align*}
        \int_\Omega u_\varepsilon^{p_k}(\cdot,t)
        &\leq
        \int_\Omega(u_0+\varepsilon)^{p_k}
        +c_4c_5p_k^{2\kappa+2}
        M_{k-1,\varepsilon}^{\frac{2(p_k+1)}{p_k}}(T)\\
        &\leq
        |\Omega|\|u_0+1\|_{L^\infty(\Omega)}^{p_k}
        +c_4c_5p_k^{2\kappa+2}
        M_{k-1,\varepsilon}^{\frac{2(p_k+1)}{p_k}}(T)
    \end{align*}
    for all $t\in(0,T)$, $T \in (0,T_{\rm max, \varepsilon})$, and $\varepsilon \in (0,1)$. Taking the supremum over $t\in(0,T)$,
    we thus obtain the recursive inequality
    \begin{align}\label{Linf.7}
        M_{k,\varepsilon}(T)
        &\leq
        1+|\Omega|\|u_0+1\|_{L^\infty(\Omega)}^{p_k}
        +c_4c_5p_k^{2\kappa+2}
        M_{k-1,\varepsilon}^{\frac{2(p_k+1)}{p_k}}(T)
        \notag\\
        &\leq
        a^{2^k}
        +b^k M_{k-1,\varepsilon}^{2+d \cdot 2^{-k}}(T)
    \end{align}
    for all $k\geq 1$, where we have set
    \[
        a:=(1+|\Omega|)\|u_0+1\|_{L^\infty(\Omega)}^3,
        \qquad
        b:=(6c_4c_5)^{2\kappa+2}
        \qquad\text{and}\qquad
        d:=\frac23.
    \]
    Indeed, the choice of $p_k=3\cdot 2^k$ ensures that
    \begin{align*}
        1+|\Omega|\|u_0+1\|_{L^\infty(\Omega)}^{p_k}
        &\leq a^{2^k},\\
        c_4c_5p_k^{2\kappa+2}
        &\leq b^k,
    \end{align*}
    and
    \[
        \frac{2(p_k+1)}{p_k}
        =2+\frac{2}{3}\cdot 2^{-k}.
    \]
    In light of \eqref{Linf.3} and \eqref{Linf.7},
    Lemma~\ref{MW} now provides a constant $c_6>0$,
    independent of $T$ and $\varepsilon$, such that
    \[
        \liminf_{k\to\infty}
        M_{k,\varepsilon}^{\frac{1}{2^k}}(T)
        \leq c_6.
    \]
    Hence, we obtain
    \begin{align*}
        \|u_\varepsilon(\cdot,t)\|_{L^\infty(\Omega)}^3
        &=\lim_{k\to\infty}
        \left(\int_\Omega
        u_\varepsilon^{p_k}(\cdot,t)\right)^{\frac{1}{2^k}}\\
        &\leq\liminf_{k\to\infty}
        M_{k,\varepsilon}^{\frac{1}{2^k}}(T)
        \leq c_6
    \end{align*}
    for all $t\in (0,T)$, $T \in (0,T_{\rm max, \varepsilon})$, and $\varepsilon \in (0,1)$. Finally, taking $T \nearrow T_{\rm max, \varepsilon}$, we deduce \eqref{Linf-1} and complete the proof.
\end{proof}
As a result of the above lemma, we can now demonstrate that the classical solutions of \eqref{2} exist globally in time.
    \begin{lemma} \label{Global}
        Under the assumptions of Theorem \ref{thm1}, for each $\varepsilon \in (0,1)$, we have $T_{\rm max, \varepsilon} = \infty$.
    \end{lemma}
    \begin{proof}
        This is an immediate consequence of Lemma \ref{Linf} and the extensibility criterion \eqref{local-2}.
    \end{proof}

Moreover, the $L^\infty$ bounds for $u_\varepsilon$ established in Lemma \ref{Linf} enable us to derive a lower bound for $v_\varepsilon$ by means of a simple comparison argument.

\begin{lemma}\label{lowv}
    Suppose that the hypotheses of Theorem~\ref{thm1} are satisfied.
    Then, for each $T>0$,
    there exists a constant $C(T)>0$, independent of $\varepsilon$,
    such that
    \begin{equation}\label{lowv-1}
        v_\varepsilon(x,t)\geq C(T)
        \qquad \text{for all }(x,t)\in\Omega\times(0,T)
        \quad\text{and }\varepsilon\in(0,1).
    \end{equation}
\end{lemma}

\begin{proof}
    In view of Lemmas~\ref{Linf} and~\ref{Global}, we can find
    $c_1>0$ such that
    \[
        \|u_\varepsilon(\cdot,t)\|_{L^\infty(\Omega)}
        \leq c_1
        \qquad \text{for all }t>0
        \quad\text{and }\varepsilon\in(0,1),
    \]
    which, together with the second equation of \eqref{2}, implies that
    \begin{align*}
        v_{\varepsilon t} \geq \Delta v_\varepsilon -c_1 v_\varepsilon \qquad \text{in }\Omega \times (0, \infty) \qquad \text{for all }\varepsilon \in (0,1).
    \end{align*}
    By applying the comparison principle, we deduce that
    \begin{align*}
         v_\varepsilon(x,t) \geq e^{-c_1t} \inf_{x\in \Omega} v_0 \geq e^{-c_1T} \inf_{x\in \Omega} v_0 \qquad \text{for all }x\in \Omega, \,t\in (0,T) \quad \text{and } \varepsilon \in (0,1),
    \end{align*}
    which finishes the proof.

\end{proof}
The uniform bounds derived above allow us to establish the following
H\"older estimates for the approximate solutions of \eqref{2}.
These estimates will play a crucial role in the subsequent compactness argument.

\begin{lemma}\label{Schauder}
    Let the hypotheses of Theorem~\ref{thm1} be satisfied.
    Then, for each $T>0$, there exist
    $\theta_1=\theta_1(T)\in(0,1)$ and $C_1(T)>0$ such that
    \begin{equation}\label{Schauder-1}
        \|u_\varepsilon\|_{C^{\theta_1,\frac{\theta_1}{2}}
        (\overline{\Omega}\times[0,T])}
        \leq C_1(T)
        \qquad \text{for all }\varepsilon\in(0,1)
    \end{equation}
    and
    \begin{equation}\label{Schauder-2}
        \|v_\varepsilon\|_{C^{\theta_1,\frac{\theta_1}{2}}
        (\overline{\Omega}\times[0,T])}
        \leq C_1(T)
        \qquad \text{for all }\varepsilon\in(0,1).
    \end{equation}
    Furthermore, given any $0<\tau<T<\infty$, there exist
    $\theta_2=\theta_2(\tau,T)\in(0,1)$ and $C_2(\tau,T)>0$
    such that
    \begin{equation}\label{Schauder-3}
        \|v_\varepsilon\|_{C^{2+\theta_2,1+\frac{\theta_2}{2}}
        (\overline{\Omega}\times[\tau,T])}
        \leq C_2(\tau,T)
        \qquad \text{for all }\varepsilon\in(0,1).
    \end{equation}
\end{lemma}

\begin{proof}
    For any $T>0$, we use Lemmas~\ref{lowv}, \ref{Unif-v},
    and~\ref{Linf}, together with \eqref{local-4}, to
    choose $c_1(T)>0$ such that
    \[
        \|u_\varepsilon(\cdot,t)\|_{L^\infty(\Omega)}
        +\|v_\varepsilon(\cdot,t)\|_{W^{1,\infty}(\Omega)}
        +\left\|\frac{1}{v_\varepsilon(\cdot,t)}
        \right\|_{L^\infty(\Omega)}
        \leq c_1(T)
    \]
    for all $t\in(0,T)$ and $\varepsilon\in(0,1)$. We invoke the
    H\"older regularity theory for degenerate parabolic
    equations developed in \cite[Theorem~1.3]{PV} to obtain
    \eqref{Schauder-1}. Likewise, standard parabolic H\"older
    estimates applied to the second equation in \eqref{2}
    yield \eqref{Schauder-2}.
    A combination of \eqref{Schauder-1} and \eqref{Schauder-2}
    shows that
    \[
        \|u_\varepsilon v_\varepsilon\|_
        {C^{\theta_1,\frac{\theta_1}{2}}
        (\overline{\Omega}\times[0,T])}
        \leq c_2(T)
        \qquad \text{for all }\varepsilon\in(0,1)
    \]
    for some $c_2(T)>0$. Hence, applying the classical
    parabolic Schauder estimates (see \cite{LSU}) to the second equation of \eqref{2}
    subject to the homogeneous Neumann boundary condition,
    we obtain \eqref{Schauder-3} and conclude the proof.
\end{proof}
Having established the required uniform estimates for the approximate
solutions, we can now pass to the limit as $\varepsilon\searrow 0$ to
obtain a global weak solution of \eqref{1} with the properties
asserted in Theorem~\ref{thm1}.

\begin{lemma}\label{conv}
    Let the assumptions of Theorem~\ref{thm1} be satisfied.
    Then there exist a sequence
    $(\varepsilon_j)_{j\in\mathbb{N}}\subset(0,1)$ with
    $\varepsilon_j\searrow 0$ as $j\to\infty$ and functions
    $u$ and $v$ satisfying \eqref{thm1-1} and \eqref{thm1-2}
    such that $u\geq 0$ and $v>0$ in
    $\overline{\Omega}\times[0,\infty)$ and, as $j\to\infty$,
    \begin{align}
        u_{\varepsilon_j}
        &\to u
        &&\text{in } C_{\mathrm{loc}}^0
        (\overline{\Omega}\times[0,\infty)),
        \label{conv-1}\\
        v_{\varepsilon_j}
        &\to v
        &&\text{in } C_{\mathrm{loc}}^0
        (\overline{\Omega}\times[0,\infty))
        \cap C_{\mathrm{loc}}^{2,1}
        (\overline{\Omega}\times(0,\infty)),
        \label{conv-2}\\
        \nabla v_{\varepsilon_j}
        &\stackrel{*}{\rightharpoonup}\nabla v
        &&\text{in } L^\infty
        (\Omega\times(0,\infty);\mathbb{R}^3).
        \label{conv-3}
    \end{align}
    Moreover, $(u,v)$ is a global weak solution of \eqref{1}
    in the sense of Definition~\ref{Def}.
\end{lemma}
\begin{proof}
{Using the lower bound for \(v_{\varepsilon}\) established in Lemma~\ref{lowv}, the estimates in Lemma~\ref{Schauder}, and the Arzel\`a--Ascoli theorem, we obtain a sequence \((\varepsilon_j)_{j \in \mathbb{N}}\) with \(\varepsilon_j \searrow 0\) as \(j \to \infty\), together with functions \(u \geq 0\) and \(v>0\) in \(\Omega\times (0,\infty)\) satisfying \eqref{thm1-1}. The convergences \eqref{conv-1} and \eqref{conv-2} hold as \(j \to \infty\). Since \((v_{\varepsilon_j})_{j \in \mathbb{N}}\) is bounded in $L^\infty \left ( (0, \infty);W^{1,\infty}(\Omega) \right )$ by \eqref{local-4} and Lemma \ref{Unif-v}, we infer that there exists a subsequence \((\varepsilon_{j_k})_{k \in \mathbb{N}}\) such that, as \(k \to \infty\),
\begin{align*}
    \nabla v_{\varepsilon_{j_k}} \stackrel{*}{\rightharpoonup} \nabla v
\end{align*}
and \(v \in L^\infty \left ( (0, \infty);W^{1,\infty}(\Omega) \right )\). By Lemma \ref{lowv}, for any \(T>0\), we can find \(C_1(T)>0\) such that
\begin{align} \label{prof.1}
    \left\| \frac{1}{v_\varepsilon(\cdot,t)} \right\|_{L^\infty(\Omega)} \leq C_1(T)
    \qquad \text{for all } t\in (0,T) \text{ and all } \varepsilon \in (0,1).
\end{align}
In light of Lemmas~\ref{Linf} and~\ref{Global}, we can find $c_2>0$ such that
\begin{align} \label{prof.2}
    \left \| u_\varepsilon(\cdot,t) \right \|_{L^\infty(\Omega)} \leq c_2 \qquad \text{for all }t\in (0, \infty) \quad \text{and } \varepsilon \in (0,1).
\end{align}
Combining \eqref{prof.1} and \eqref{prof.2} with Lemma \ref{Lp0}, we can find \(C_3(T)>0\) such that
\begin{align*}
    \int_0^T \int_\Omega |\nabla u_\varepsilon^2|^2
    &=4 \int_0^T \int_\Omega v_\varepsilon u_\varepsilon^2 |\nabla u_\varepsilon|^2 \cdot \frac{1}{v_\varepsilon}  \notag \\
    &\leq 4 C_1(T)c_2^2 \int_0^\infty \int_\Omega v_\varepsilon  |\nabla u_\varepsilon|^2  \notag \\
    &\leq C_3(T) \qquad \text{for all } \varepsilon \in (0,1),
\end{align*}
which implies that
\begin{align*}
    \left( \nabla u^2_\varepsilon \right)_{\varepsilon \in (0,1)}
    \text{ is bounded in } L^2_{loc}\left(\bar{\Omega}\times [0, \infty); \mathbb{R}^n \right).
\end{align*}
Thus, there exists a subsequence of \((\varepsilon_{j_k})_{k \in \mathbb{N}}\), still denoted by \((\varepsilon_{j_k})_{k \in \mathbb{N}}\), such that, as \(k \to \infty\),
\begin{align*}
    \nabla u_{\varepsilon_{j_k}}^2 \rightharpoonup \nabla u^2 \qquad \text{in }L^2_{loc}(\bar{\Omega}\times[0, \infty); \mathbb{R}^n),
\end{align*}
and \(\nabla u^2 \in L^2_{loc}(\bar{\Omega}\times[0, \infty); \mathbb{R}^n)\). Furthermore, invoking \eqref{conv-1} and \eqref{prof.2}, we infer that
\begin{align*}
    u \in L^\infty(\Omega \times (0,\infty)).
\end{align*}
Thus, \eqref{Def.1}, \eqref{Def.2}, and \eqref{thm1-2} follow. Finally, these convergence properties allow us to establish \eqref{Def.3} and \eqref{Def.4} by letting \(\varepsilon=\varepsilon_{j_k} \searrow 0\) in the corresponding weak formulations associated with \eqref{2}.}
\end{proof}
We are now in a position to prove our main results. First, we establish the global existence and boundedness of weak solutions.
\begin{proof}[Proof of Theorem \ref{thm1}]
Theorem \ref{thm1} is an immediate consequence of Lemma \ref{conv}.
\end{proof}
Next, we establish the asymptotic behavior of global weak solutions of \eqref{1}.
\begin{proof}[Proof of Proposition \ref{thm2}]
    We follow the proof of Theorem~1.2 in \cite{Le2026JDE} almost verbatim.
\end{proof}
Finally, we prove our result on nontrivial large-time stabilization.

\begin{proof}[Proof of Proposition \ref{Prop2}]
    The result follows by slightly modifying the proof of Lemma~5.4 in \cite{Winkler2024}.
\end{proof}

\section*{Declarations}
\paragraph{Conflict of Interest} The author declares that there is no conflict of interest.

\paragraph{Declaration of Generative AI and AI-Assisted Technologies}
During the preparation of this manuscript, the author used
ChatGPT (OpenAI) to improve the language and readability and
to check the logical structure and mathematical computations
in the proofs. In addition, while examining an existing
argument for the subcritical case $\alpha<2$, the author
discussed possible modifications of the entropy functional
with ChatGPT. A suggestion arising from these discussions
inspired the author to introduce the modified entropy
functional used in Lemma~\ref{LGPT} for the critical case
$\alpha=2$. The author independently reviewed and verified
all mathematical arguments and takes full responsibility
for the content of this manuscript.

\paragraph{Acknowledgments} This work was supported by the Hangzhou Postdoctoral Research Grant.

     \paragraph{Data Availability}
 Data sharing is not applicable to this article because no datasets were generated or analyzed during
the current study.

\end{document}